\documentclass[a4paper, 10pt]{article}

\usepackage[a4paper, left = 25mm, right = 25mm, top = 25mm, bottom = 30mm]{geometry}
\usepackage{amsmath, amssymb, amsthm}
\usepackage{mathtools}
\usepackage{graphicx}
\usepackage{caption}
\usepackage{algpseudocode}
\usepackage{algorithm}
\usepackage{multicol, multirow}
\usepackage{xcolor}
\usepackage[hidelinks]{hyperref}

\allowdisplaybreaks

\theoremstyle{plain}
\newtheorem{theorem}{Theorem}
\newtheorem{prop}[theorem]{Proposition}
\newtheorem{lemma}[theorem]{Lemma}

\theoremstyle{definition}
\newtheorem{definition}[theorem]{Definition}
\newtheorem{assum}[theorem]{Assumption}
\theoremstyle{remark}
\newtheorem{rem}[theorem]{Remark}
\newtheorem{example}[theorem]{Example}
\newtheorem{note}[theorem]{Note}
\numberwithin{theorem}{section}
\numberwithin{equation}{section}

\newcommand\Z{\mathbb{Z}}

\newcommand\R{\mathbb{R}}

\newcommand\T{\mathbb{T}}
\newcommand\vhi{\varphi}
\newcommand\eps{\varepsilon}

\newcommand\bsym[1]{\boldsymbol{#1}}

\newcommand\del{\partial}
\renewcommand\bar[1]{\overline{#1}}

\newcommand\tr[1]{\mathrm{Tr}\, {#1}}

\title{
\emph{Monotone semi-Lagrangian-type scheme for viscous Hamilton--Jacobi equations}
}
\author{
Haruka Nakamura\thanks{Graduate School of Mathematical Sciences, The University of Tokyo, 3-8-1 Komaba, Meguro-ku, Tokyo 153-8914, Japan. Corresponding author: \texttt{nakamura-haruka@g.ecc.u-tokyo.ac.jp}}
}

\date{\today}

\begin{document}

\maketitle

\begin{abstract}
We study terminal value problems for viscous Hamilton--Jacobi equations with a constant positive diffusion coefficient and periodic boundary conditions. Some mean field game algorithms solve these equations repeatedly, so both the cost per grid update and the number of time steps matter. Standard semi-Lagrangian (SL) schemes minimize over controls at each update, interpolating for each trial control. Explicit centered differences for diffusion typically restrict the time step $\Delta t$ to $\mathcal{O}((\Delta x)^2)$ for spatial mesh size $\Delta x$. Our explicit scheme combines a numerical Hamiltonian with a diffusion approximation inspired by SL schemes. For a Lax--Friedrichs numerical Hamiltonian, choosing $\Delta t=c\Delta x$ with sufficiently small $c>0$ independent of the diffusion coefficient ensures monotonicity on grid functions with prescribed slope bounds. In optimal control, the Legendre transform of the Lagrangian (running cost) may yield the Hamiltonian in closed form. Our scheme is particularly useful in this case because grid updates require no minimization. It also applies when evaluating the Hamiltonian requires minimization. We prove a first-order maximum-norm error bound for sufficiently smooth solutions. For Lipschitz terminal data, we establish uniform convergence to the viscosity solution under suitable assumptions. One-dimensional experiments compare accuracy and computational cost.
\end{abstract}


\medskip


\section{Introduction}

We study the terminal value problem for the viscous Hamilton--Jacobi (HJ) equation
\begin{equation}
\label{HJB_eq}
\begin{dcases}
-\del_t u - \nu \Delta u + H(t, x, \nabla u) = 0 & \text{in } Q := [0, T) \times \T^d, \\
u(T, \cdot) = u_T & \text{in }\T^d, 
\end{dcases}
\end{equation}
where $T>0$ is the terminal time and $\nu>0$ is a constant diffusion coefficient. The spatial domain is the torus $\T^d=(\R/\Z)^d$, with periodic boundary conditions. The closed cylinder is $\bar{Q} = [0, T] \times \T^d$. The terminal value $u_T:\T^d\to\R$ and the Hamiltonian $H:\bar{Q}\times\R^d\to\R$ are given. We write $p$ for the gradient argument of $H(t, x, p)$. In stochastic optimal control with constant isotropic diffusion, the dynamic programming principle yields a Hamilton--Jacobi--Bellman (HJB) equation of the form \eqref{HJB_eq} for the value function \cite{BC97, FS06}.

Our motivation comes from mean field games (MFGs), in which each player's cost depends on the population distribution \cite{H06, LL07}. Given a distribution over time, each player solves an optimal control problem. The value function satisfies an HJB equation, and the optimal controls determine the evolution of the distribution through a Fokker--Planck equation \cite{ACDPS20, P15}. At equilibrium, the resulting distribution agrees with the one used to compute the controls.

Some MFG algorithms \cite{I23, LP25, NS26_discrete} update the distribution by solving the HJB equation backward and the Fokker--Planck equation forward in time. Each iteration requires an HJB solve over the full time interval. We therefore seek to reduce both the work per grid update and the number of time steps.

\subsection{The optimal control problem and two forms of the HJB equation}

The cost of each update depends in part on whether we minimize over controls before or after discretizing the equation. To illustrate the difference, consider the following stochastic control problem. Let $A=\R^d$ be the control set and let $B$ be a $d$-dimensional Brownian motion. We take $\mathcal A$ to be the set of $A$-valued controls that are progressively measurable with respect to the filtration generated by $B$ and for which the state equation and expected cost below are well defined \cite[Chapter 1]{KS91}. Under a control $\alpha\in\mathcal A$, the state $X_s$ starting at position $x$ at time $t$ satisfies
\begin{equation}
\label{eq:sde}
\begin{dcases}
dX_s = \alpha_s\, ds + \sqrt{2\nu}\, dB_s & s\in(t, T], \\
X_t = x.
\end{dcases}
\end{equation}
Given the Lagrangian $L:\bar{Q}\times A\to\R$, i.e., the running cost per unit time, and the terminal cost $u_T$, the value function $u(t, x)$ is the infimum of the expected total cost, 
\begin{equation}
\label{eq:sop}
\inf_{\alpha\in\mathcal A} \mathbb{E} \left[\int_t^T L(s, X_s, \alpha_s)\, ds+u_T(X_T)\right].
\end{equation}
The corresponding Hamiltonian is given by the Legendre transform of $L(t, x, \cdot)$ evaluated at $-p$,
\begin{equation}
\label{eq:Lagrangian_and_Hamiltonian}
H(t, x, p) = \sup_{v\in A} \left[-p\cdot v-L(t, x, v)\right].
\end{equation}
Under standard assumptions, the value function $u$ is a viscosity solution of \eqref{HJB_eq} \cite{BC97, FS06} (see Section \ref{sec:notations} for the definition). Substituting \eqref{eq:Lagrangian_and_Hamiltonian} into \eqref{HJB_eq} gives the same equation in Bellman form, 
\begin{equation}
\label{HJB_eq_Bellman}
\begin{dcases}
\del_t u + \inf_{a\in A}\left[\nu\Delta u + a\cdot\nabla u + L(t, x, a)\right]=0 & \text{in }Q, \\
u(T, \cdot)=u_T & \text{in }\T^d.
\end{dcases}
\end{equation}

In \eqref{HJB_eq_Bellman}, the control $a$ appears explicitly. For some running costs, we can evaluate the supremum in \eqref{eq:Lagrangian_and_Hamiltonian} in advance. For example, given $h:\bar{Q}\to\R^d$, we have
$$
 L(t, x, v)=\frac{1}{2} |v-h(t, x)|^2 \quad \Longrightarrow \quad H(t, x, p)=\frac{1}{2} |p|^2-h(t, x)\cdot p.
$$
Similarly, if $\gamma>1$ and $1/\gamma+1/\gamma'=1$, the running cost $L(v)=|v|^{\gamma'}/\gamma'$ gives $H(p)=|p|^\gamma/\gamma$.

We focus on Hamiltonians that admit a closed-form expression, as in the examples above, and refer to them as \emph{prescribed Hamiltonians}. The explicit formula for $H(t, x, p)$ may be derived from $L$ or given directly by the model. For example, the crowd model in \cite{B23} uses a quadratic Hamiltonian to describe the motion of pedestrians as a cylinder passes through the crowd. Such a formula allows us to evaluate $H$ at an approximate gradient without optimizing over controls. To reduce the cost of each grid update in the iterative MFG algorithms discussed above, we seek to retain this advantage after discretization. As explained in Subsection \ref{subsec:contributions}, our scheme also applies when $H$ has no closed form and its value must be computed from $L$.

\subsection{Existing numerical methods and monotonicity}

A common approach to the Bellman form \eqref{HJB_eq_Bellman} is the semi-Lagrangian (SL) method \cite{CF95, FF14, DJ13}. To step backward in time at a given grid point, we first fix a trial control and interpolate the grid values at the points reached under that control. We then average the interpolated values, add the cost for the step, and take the infimum over controls (see \eqref{eq:SL_update} for the one-dimensional case).

An update is called \emph{monotone} if one time step preserves the pointwise order of two grid functions. Since interpolation with nonnegative weights and averaging preserve this order for each fixed control, the SL update obtained by taking the infimum over controls is monotone (see also \eqref{eq:SL_update}). Monotonicity is important because the value function need not be smooth. Barles and Souganidis \cite{BS91} showed that, when the equation satisfies a comparison principle (see Assumption \ref{assum:comparison_principle}), a monotone, stable, and consistent scheme converges to the viscosity solution. In our periodic setting, we can extend the grid values periodically before interpolating. On bounded domains, points outside the domain require special treatment (see \cite{CCDS23, CPS25}).

The SL scheme with linear interpolation in \cite[Corollary 5.1]{DJ13} allows a time step $\Delta t$ proportional to the spatial mesh size $\Delta x$. In \eqref{HJB_eq_Bellman}, the drift, i.e., the coefficient of $\nabla u$, is the control $a$ itself. The uniform drift bound in \cite[Assumption (A1)]{DJ13} would therefore require a bounded control set. In the SL update \eqref{eq:SL_update}, each trial control $a$ shifts the interpolation points by $a\Delta t$. Debrabant and Jakobsen also consider an approximation in which drift and diffusion are treated separately \cite[Section 5.1]{DJ13}. For \eqref{HJB_eq_Bellman}, their approximation of the drift term still involves interpolating the grid values at a point that depends on $a$. In both cases, the interpolated values depend on the control, so a closed-form expression for $H$ alone does not eliminate the minimization, even with bounded controls. At every grid point and time step, one generally has to solve a minimization problem or compare the values for a discrete set of controls. This issue arises even in the first-order MFG of \cite{CS14}, where $H(p)=|p|^2/2$.

Other discretizations of the Bellman equation also retain the optimization over controls. The filtered scheme of Bokanowski, Picarelli and Reisinger \cite{BPR18} uses a higher-order approximation when it is sufficiently close to a monotone one and the monotone approximation otherwise. In their implicit second-order backward differentiation scheme \cite{BPR21}, the optimization involves unknown values at neighboring grid points, so each time step generally requires solving a coupled system of Bellman equations.

Another approach is to discretize the gradient term in \eqref{HJB_eq} directly. A function that approximates $H(t, x, \nabla u)$ using differences of nearby grid values is called a \emph{numerical Hamiltonian}. For first-order HJ equations, which have no diffusion, numerical Hamiltonians have been used to construct monotone finite difference schemes and prove convergence to the viscosity solution \cite{CL84, Sou85}.

Feng and Lewis \cite{FL21} proposed a finite difference method for second-order elliptic HJB equations. Zhong and Qiu \cite{ZQ24} combine a similar spatial discretization with the forward Euler method for fully nonlinear parabolic equations. Both analyses use generalized monotonicity, which specifies whether the numerical operator is nondecreasing or nonincreasing in each discrete derivative argument. Increasing the central grid value increases the backward difference and decreases the forward difference. Thus generalized monotonicity alone does not imply that a time step preserves pointwise order.

For Bellman operators as in \cite{FL21}, uniformly bounded drifts imply global Lipschitz continuity in the gradient. Even $H(p)=|p|^2/2$ fails this global condition, since $\nabla_p H(p)=p$. We explain in Subsection \ref{subsec:contributions} how a bound on the difference quotients between adjacent grid points allows us to include such Hamiltonians.

Even when direct evaluation of a prescribed Hamiltonian $H$ eliminates the need to optimize over controls, the treatment of diffusion in \eqref{HJB_eq} can still require many time steps. With explicit centered differences for diffusion, monotonicity typically requires a Courant--Friedrichs--Lewy (CFL) condition of the form $\Delta t\le C(\Delta x)^2$, where $C$ is independent of the mesh. For example, with the constant diffusion coefficient used here and no artificial diffusion, the second inequality in \cite[Eq.~(1.12)]{GTZ26} gives $\Delta t\le(\Delta x)^2/(2d\nu)$.

At fixed $\Delta x$, this bound becomes less restrictive as $\nu$ decreases. A centered approximation of the drift can, however, impose a further restriction on $\Delta x$. In one dimension with a fixed nonzero drift $b$ and no artificial diffusion, the first inequality in \cite[Eq.~(1.12)]{GTZ26} requires $|b|\Delta x\le 2\nu$. Combining the two inequalities gives $\Delta t\le 2\nu/|b|^2$. Thus small diffusion can require both a finer spatial grid and more time steps.

For the quadratic Hamiltonian $H(t, x, p)=|p|^2/2-h(t, x)\cdot p$ introduced above, the Cole--Hopf transformation $\vhi=\exp(-u/(2\nu))$ reduces \eqref{HJB_eq} to a linear parabolic equation \cite{K05}. This approach has been used in iterative methods for MFGs \cite{I23, NS26_discrete}. The transformation cancels the quadratic term in $\nabla u$ but leaves the diffusion coefficient $\nu$ unchanged. Thus explicit centered differences for diffusion still impose the same parabolic time-step restriction (see Subsection \ref{subsec:experiment1}).

One can also treat diffusion implicitly. In the MFG schemes of \cite{AC10, A13}, even with the population distribution fixed, the discrete Laplacian and the numerical Hamiltonian both involve unknown grid values at the new time level. The HJB step thus generally requires solving a nonlinear system. In the $\theta$-scheme of \cite{BLP23}, used in the iterative method of \cite{LP25}, only a fraction $\theta\in(1/2, 1)$ of the diffusion is treated implicitly. This step requires solving a linear system. The remaining diffusion and the drift are treated explicitly by centered differences. For fixed $\theta$ and a fixed bound on the controls, the CFL conditions for this explicit step again require a finer spatial grid as $\nu$ decreases \cite[Section 2.3]{BLP23}.

The analysis in \cite[Assumption A(1)]{BLP23} also requires $L$ to be Lipschitz in $x$ uniformly over the controls. For $L(t, x, v)=|v-h(t, x)|^2/2$, the difference $L(t, x, v)-L(t, y, v)$ contains $-v\cdot(h(t, x)-h(t, y))$. Hence, when $h$ varies in $x$, the Lipschitz constant cannot be chosen uniformly over $v\in\R^d$. For Lipschitz $h$, the spatial Lipschitz constant of $H$ grows at most linearly in $|p|$, as allowed in Subsection \ref{subsec:assumption}.

To approximate diffusion explicitly, we draw on the averaging step of the SL method \cite{CL96, DJ13}. For diffusion alone, we average values interpolated at points placed symmetrically about the central grid point, independently of the control. We call this an \emph{SL-type approximation} of diffusion (see Subsection \ref{subsec:prop_scheme}). The average preserves pointwise order without the restriction $\Delta t\le C(\Delta x)^2$, but it can give zero weight to the central grid value. Simply adding a numerical Hamiltonian term can then destroy monotonicity. In Example \ref{example:approx_derivative2}, the CFL condition that restores monotonicity forces $\Delta t\le C(\Delta x)^2$. Under this restriction, the term $(\Delta x)^2/\Delta t$ in the usual interpolation error estimate does not tend to zero, so that estimate alone cannot establish consistency.

\subsection{Contributions of this paper}
\label{subsec:contributions}

Our aim is to construct an explicit scheme that retains the computational advantage of a closed-form Hamiltonian while allowing a time step proportional to the spatial mesh size. The main difficulty is to achieve both monotonicity and consistency under this time-step scaling when a numerical Hamiltonian is combined with an SL-type approximation of diffusion. Our two main contributions are as follows.

\begin{itemize}
\item[(1)] Building on the scheme of Crandall and Lions \cite{CL84} for first-order HJ equations, we discretize the gradient term directly using a numerical Hamiltonian and use the SL-type approximation only for diffusion. We reserve part of the weight at the central grid point for the Hamiltonian term and adjust the distance to the interpolation points to retain the prescribed diffusion coefficient (see Subsection \ref{subsec:derivation_scheme}). The weight needed for monotonicity is thus available even when the central grid value makes no contribution to the SL average. With the numerical Hamiltonian of Lax--Friedrichs (LF) type in Example \ref{example:lf_hamiltonian}, we substitute the centered difference approximation of the gradient into $H$. When $H$ is available in closed form, as in the crowd model above, this eliminates control minimization at every grid point and time step.

This allocation of the central weight allows us to satisfy the LF-type CFL condition \eqref{ineq:monotone_cond} with $\Delta t=c\Delta x$ for sufficiently small $c>0$ (Example \ref{example:num_Hamilonian1}). The scheme is then monotone on grid functions whose difference quotients lie in a prescribed range (Definition \ref{def:conditional_monotonicity_scheme}). The same choice satisfies both consistency conditions in \eqref{eq:viscosity_mesh_conditions}. In particular, $(\Delta x)^2/\Delta t=\Delta x/c\to0$. With the other data fixed, $c$ can be chosen independently of $\nu$, so decreasing $\nu$ does not require additional time steps to preserve monotonicity on a fixed spatial grid.

\item[(2)] We derive mesh-independent bounds on the numerical solution and its difference quotients (Theorem \ref{main_thm1}). The bound on the difference quotients also applies to the spatial Lipschitz constant of the viscosity solution (Theorem \ref{main_thm4}). We can therefore restrict the monotonicity requirement to a bounded range of slopes and treat Hamiltonians that are only locally Lipschitz continuous in $p$. Our analysis does not require convexity of $H$ in $p$.

For sufficiently smooth solutions and terminal data, we obtain a maximum-norm error estimate (Theorem \ref{main_thm2}). In particular, the LF-type scheme is first-order accurate for $\Delta t=c\Delta x$ (Remark \ref{rem:main_thm2}). Under the assumptions of Theorem \ref{main_thm3}, including a comparison principle, we also prove uniform convergence to the viscosity solution for Lipschitz terminal data.
\end{itemize}

When $H$ has no closed form, we can still use \eqref{eq:Lagrangian_and_Hamiltonian} to compute $H(t, x, p)=-\inf_{v\in A}[L(t, x, v)+p\cdot v]$. If $L(t, x, \cdot)$ is convex, so is the objective in this minimization. Even in this case, the SL objective in \eqref{eq:SL_update} can be nonconvex because it includes piecewise linear interpolation at points that depend on the control. Evaluating $H$ can therefore be considerably simpler. Proposition \ref{prop:lf_lagrangian_given} gives conditions under which the Lipschitz bounds in the LF-type CFL condition can also be estimated from $L$.

Section \ref{sec:notations} introduces the notation and assumptions. Section \ref{sec:prop_scheme} derives the scheme and its monotonicity conditions. We state the main results in Section \ref{sec:main_result} and prove them in Sections \ref{sec:proof_main_thm1} and \ref{sec:proof_main_thm2}. Section \ref{sec:numerical_experiment} compares accuracy and computation time in one dimension. Section \ref{sec:conclusion} concludes with directions for future work.

\section{Notations, Assumptions and Viscosity Solutions}
\label{sec:notations}

\subsection{Function Spaces}

Let $X$ denote $\T^d$, $Q$, $\bar{Q}$, $[0, T)$ or $[0, T]$. For $x,y\in\T^d$, $|x-y|$ denotes the distance on the flat torus. We write $\del_i = \del_{x_i}$, $\del_i\del_j = \del_{x_i}\del_{x_j}$ and so on.
\begin{itemize}
\item For any $k \in \Z_{\ge 0}$, $\mathcal{C}^k(X)$ denotes the space of functions of class $\mathcal{C}^k$ on $X$ valued in $\R$. We simply write $\mathcal{C} := \mathcal{C}^0$.
\item For any $\eta \in (0, 1]$, the set of functions whose derivatives up to order $k$ are H\"{o}lder continuous of order $\eta$ is denoted by $\mathcal{C}^{k + \eta}(X)$. 
The function $u$ of $\mathcal{C}(Q)$ belongs to $\mathcal{C}^{\frac{\eta}{2}, \eta}(Q)$ if and only if $u(\cdot, x) \in \mathcal{C}^{\frac{\eta}{2}}([0, T))$ and $u(t, \cdot) \in \mathcal{C}^{\eta}(\T^d)$, with the respective H\"{o}lder bounds uniform in $x$ and $t$. If $\del_t u, \del_i u, \del_i \del_j u \in \mathcal{C}^{\frac{\eta}{2}, \eta}(Q)$ ($1 \le i, j \le d$), we write as $u\in \mathcal{C}^{1+\frac{\eta}{2}, 2+\eta}(Q)$.
\item Moreover, for $\eta = 2$, we interpret $\mathcal{C}^{1+\frac{\eta}{2}, 2+\eta}(Q)$ as $\mathcal{C}^{1+1, 3+1}(Q)$, where ``$+1$'' means that the highest-order derivatives are Lipschitz continuous with respect to the corresponding variables.
\item $L^{\infty}(X)$ denotes the space of essentially bounded functions on $X$ with the equipped norm $\|\cdot\|_{L^{\infty}(X)}$.
\end{itemize}
For the above H\"{o}lder spaces on $\bar{Q}$, the function and its indicated derivatives are continuous up to $t=0$ and $t=T$, with the corresponding bounds up to both endpoints.

\subsection{Discretization Parameters and Numerical Hamiltonians}

For the discretization, we define a uniform mesh on $\bar{Q}$:

\begin{itemize}
\item Let $\Delta t = T/N_t, \Delta x = 1/N_x$, where $N_t$ and $N_x$ are partition numbers in $t$ and $x$, respectively.
\item Let $\Lambda_t := \{0, 1, \dots, N_t\}$ and $\Lambda_x := \{0, 1, \dots, N_x-1\}$, and let
\begin{align*}
\mathcal{G}_{\Delta x} := \left\{x_i = i \Delta x ; i = (i_1, i_2, \dots, i_d)\in \Lambda_x^d\right\}, \qquad \mathcal{G} := \left\{(t_n, x_i) = (n \Delta t, i \Delta x) ; (n, i) \in \Lambda_t \times \Lambda_x^d\right\}.
\end{align*}
Of course, different mesh sizes may be used in different spatial directions. However, we do not consider this generalization here.
\item We denote by $\mathcal{B}(\mathcal{G}_{\Delta x})$ and $\mathcal{B}(\mathcal{G})$ the set of bounded $\R$-valued functions on $\mathcal{G}_{\Delta x}$ and $\mathcal{G}$, respectively. For $\phi \in \mathcal{B}(\mathcal{G}_{\Delta x})$, we simply write $\phi_i = \phi(x_i)$ ($i \in \Lambda_x^d$). Spatial indices are taken modulo $N_x$ in each direction. In one dimension, for example, $\phi_{-1} = \phi_{N_x-1}$ and $\phi_{N_x} = \phi_0$.
\item For $\phi \in \mathcal{B}(\mathcal{G})$ and $\psi : \bar{Q} \to \R$, respectively, set
$$
\|\phi\|_{\infty} := \max_{(n, i) \in \Lambda_t \times \Lambda_x^d} |\phi_{n, i}| \qquad \text{and} \qquad \|\psi\|_{\infty} := \max_{(n, i) \in \Lambda_t \times \Lambda_x^d} |\psi(t_n, x_i)|.
$$
For a grid function with only a spatial index, we use $\|\phi\|_\infty:=\max_{i\in\Lambda_x^d}|\phi_i|$. Note that we distinguish between the norm $\|\cdot\|_{L^{\infty}}$ and the norm $\|\cdot\|_{\infty}$.
\item Let $e_k$ denote the $k$-th canonical basis vector of $\R^d$. We use the same notation for shifts of indices in $\Lambda_x^d$, that is, for $i = (i_1, i_2, \dots, i_d) \in \Lambda_x^d$, we write
$$
i + e_k = (i_1, i_2, \dots, i_k+1, \dots, i_d).
$$
\end{itemize}

We also introduce an interpolation operator. In the one-dimensional case, let $\mathcal{I} =\mathcal{I}_{\Delta x}$ denote the $\mathbb{P}_1$ interpolation operator associated with the grid $\mathcal{G}_{\Delta x}$, defined by
$$
\mathcal{I}[\phi](x) := \sum_{i \in \Lambda_x} \phi_i\beta_i(x) \qquad (\phi\in\mathcal{B}(\mathcal{G}_{\Delta x})), 
$$
where $\beta_j$ is the piecewise linear basis function associated with the node $x_j$. In higher dimensions, for $x =(x_1, \dots, x_d)$ and $j =(j_1, \dots, j_d) \in \Lambda_x^d$, we define
$$
\mathcal{I}[\phi](x) := \sum_{j \in \Lambda_x^d} \phi_j \beta_j^d(x) \qquad (\phi\in\mathcal{B}(\mathcal{G}_{\Delta x})), 
$$
where $\beta_j^d(x) := \prod\limits_{k=1}^d \beta_{j_k}(x_k)$. We also use the same notation $\mathcal{I}$ for the interpolation of functions on $\T^d$.

We will use the following well-known interpolation error estimate (see, for example, \cite[Chapter 8]{QS07}):
\begin{lemma}
\label{lem:interp_error}
Let $\phi \in \mathcal{C}^2(\T^d)$. Then, we have
$$
\left\|\phi - \mathcal{I}[\phi]\right\|_{L^{\infty}(\T^d)} \le C(\Delta x)^2, 
$$
where the constant $C > 0$ depends on $\|D^2 \phi\|_{L^{\infty}(\T^d)}$.
\end{lemma}

Next, we introduce a discretization of the Hamiltonian term $H(t_n, x_i, \nabla u(t_n, x_i))$. To approximate this term at each grid point $(t_n, x_i)$, we employ a numerical Hamiltonian defined in terms of finite differences. The numerical Hamiltonian is chosen to be consistent with $H$ while ensuring the monotonicity of the resulting finite difference scheme.

Let $\bsym{l} := (l_1, \dots, l_d)$ and $\bsym{m} := (m_1, \dots, m_d)$, where $l_k, m_k\in \Z_{\ge 0}$ ($k =1, \dots, d$). In each coordinate direction $x_k$, we consider a collection of shifted forward finite differences, with $l_k$ shifts in the negative $x_k$-direction and $m_k$ shifts in the positive $x_k$-direction. More precisely, for each $k =1, \dots, d$ and $r \in \{-l_k, \dots, m_k\}$, we define the forward finite difference approximation of $\partial_{x_k} \phi$ at $x_{i+re_k}$ by
$$
\delta_{k, r}\phi_i := \frac{\phi_{i+(r+1)e_k} - \phi_{i+re_k}}{\Delta x} \qquad (\phi \in \mathcal{B}(\mathcal{G}_{\Delta x})),
$$
where we also write $\phi_i=\phi(x_i)$ for the restriction of a function on $\T^d$ to the grid. We then set
$$
\mathcal{D}_k \phi_i := \left(\delta_{k, -l_k} \phi_i, \delta_{k, -l_k+1} \phi_i, \dots, \delta_{k, m_k} \phi_i\right) \in \R^{l_k+m_k+1}.
$$
In the one-dimensional case, we omit the spatial-direction index $k$ and write
$$
\delta_r \phi_i = \frac{\phi_{i+(r+1)}-\phi_{i+r}}{\Delta x}, \qquad \mathcal{D} \phi_i := \left(\delta_{-l}\phi_i, \delta_{-l+1}\phi_i, \dots, \delta_m \phi_i\right) \in \R^{l+m+1}.
$$
\begin{definition}[Numerical Hamiltonian]
A function
$$
\mathcal{H} : \bar{Q} \times \prod_{k =1}^d \R^{l_k+m_k+1} \to \R
$$
is called a \emph{numerical Hamiltonian} of $H$, associated with $(\bsym{l}, \bsym{m})$, if it provides the approximation
\begin{equation*}
H\left(t_n, x_i, \nabla \phi(x_i)\right) \approx \mathcal{H}\left(t_n, x_i, \mathcal{D}_1 \phi_i, \mathcal{D}_2 \phi_i, \dots, \mathcal{D}_d \phi_i\right)
\end{equation*}
for smooth test functions $\phi : \T^d \to \R$.
\end{definition}

We now define the consistency of the numerical Hamiltonian: 

\begin{definition}[Consistency]
For $p = (p_1, \dots, p_d) \in \R^d$, we set $\bsym{p}_k = (p_k, \dots, p_k) \in \R^{l_k+m_k+1}$ for $k =1, 2, \dots, d$. A numerical Hamiltonian $\mathcal{H}$ of $H$ is said to be \emph{consistent} if
$$
\mathcal{H}\left(t, x, \bsym{p}_1, \bsym{p}_2, \dots, \bsym{p}_d\right) = H(t, x, p)
$$
for every $(t, x) \in \bar{Q}$ and $p \in \R^d$.
\end{definition}

We give two examples of consistent numerical Hamiltonians. For the corresponding finite difference approximations, see \cite[Section 2]{CL84} and \cite[Chapter 5]{FF14}.

\begin{example}[LF-type numerical Hamiltonian]
\label{example:lf_hamiltonian}
Take $l_k=1$ and $m_k=0$ in each direction. At $x_i$, the arguments $a_k$ and $b_k$ represent the backward slope $\delta_{k, -1}\phi_i$ and the forward slope $\delta_{k, 0}\phi_i$, respectively. For a numerical viscosity parameter $\theta>0$, define
$$
\mathcal{H}(t, x, (a_k, b_k)_{k=1}^d)
:= H\left(t, x, \left(\frac{a_k+b_k}{2}\right)_{k=1}^d\right)
-\frac{\theta}{2}\sum_{k=1}^d(b_k-a_k).
$$
The first term uses the centered slopes, and the viscosity term vanishes when $a_k=b_k=p_k$ for every $k$. The choice of $\theta$ depends on the scheme.
\end{example}

\begin{example}[Upwind numerical Hamiltonian]
\label{example:upwind_hamiltonian}
In one dimension, take $l=1$ and $m=0$, and suppose that $H=H(p)$ is nonincreasing on $(-\infty, p_0]$ and nondecreasing on $[p_0, \infty)$ for some $p_0\in\R$. For the backward and forward slopes $a$ and $b$, respectively, define
$$
\mathcal{H}(a, b) := H(\max\{a, p_0\})+H(\min\{b, p_0\})-H(p_0).
$$
The first term uses the backward slope when $a>p_0$, and the second uses the forward slope when $b<p_0$. For $a=b=p$, we have $\mathcal{H}(p, p)=H(p)$.
\end{example}

\subsection{Assumptions}
\label{subsec:assumption}

Here, we collect the assumptions that will be imposed throughout this paper.

\begin{assum}
The terminal datum $u_T : \T^d \to \R$ is Lipschitz continuous: there exists a constant $L_{u_T} \ge 0$ such that
$$
|u_T(x) - u_T(y)| \le L_{u_T} |x-y| \qquad (x, y \in \T^d).
$$
\end{assum}

For the Hamiltonian $H$ and the numerical Hamiltonian $\mathcal{H}$, we assume the following:

\begin{assum}
Let $H \in \mathcal{C}(\bar{Q} \times \R^d)$ and let $\boldsymbol{l} =(l_1, \dots, l_d)$ and $\boldsymbol{m} =(m_1, \dots, m_d)$, where $l_k, m_k \in \Z_{\ge 0}$ for $k =1, \dots, d$. We assume that $\mathcal{H} : \bar{Q} \times \prod\limits_{k =1}^d \R^{l_k+m_k+1} \to \R$ is a consistent numerical Hamiltonian of $H$. Moreover, we impose the following assumptions:
\begin{itemize}
\item[(H1)] 
$\mathcal{H}$ is Lipschitz continuous with respect to $x$: there exist constants $C_{\mathcal{H}}^x, L_{\mathcal{H}}^x \ge 0$ such that
\begin{equation}
\label{assum:numH_Lipx}
\left|\mathcal{H}(t, x, \bsym{a}_1, \dots, \bsym{a}_d)-\mathcal{H}(t, y, \bsym{a}_1, \dots, \bsym{a}_d)\right|\le \left(L_{\mathcal{H}}^x \|\bsym{a}\|+C_{\mathcal{H}}^x\right) |x-y|
\end{equation}
for all $t\in[0, T]$, $x, y \in \T^d$, and $\bsym{a}_k = (a_{k, -l_k}, \dots, a_{k, m_k}) \in \R^{l_k+m_k+1}$. Here, we have defined
$$
\bsym{a} := (\bsym{a}_1, \dots, \bsym{a}_d) \in \prod_{k =1}^d \R^{l_k+m_k+1}, \qquad \|\bsym{a}\| := \max_{\substack{1\le k\le d\\ -l_k\le r\le m_k}}|a_{k, r}|.
$$
\item[(H2)] $\mathcal{H}$ is locally Lipschitz continuous with respect to its finite-difference arguments. More precisely, for every $R\ge 0$, there exists a constant $L_{\mathcal{H}}^p(R)\ge 0$ such that
\begin{equation}
\label{assum:numH_Lipp}
\left|\mathcal{H}(t, x, \bsym{a}_1, \dots, \bsym{a}_d)-\mathcal{H}(t, x, \bsym{b}_1, \dots, \bsym{b}_d)\right|\le L_{\mathcal{H}}^p(R)|\bsym{a}-\bsym{b}|
\end{equation}
for all $(t, x)\in \bar{Q}$ and $\bsym{a} = (\bsym{a}_1, \dots, \bsym{a}_d), \bsym{b} = (\bsym{b}_1, \dots, \bsym{b}_d)
\in\prod\limits_{k =1}^d \R^{l_k+m_k+1}$ satisfying $\|\bsym{a}\|, \|\bsym{b}\|\le R$. Here $|\bsym{a}-\bsym{b}|$ denotes the Euclidean norm of the vector of all stencil differences.
\end{itemize}

\end{assum}

\begin{rem}
\label{rem:assum_Hamitlonian_itself}
Consider the LF-type numerical Hamiltonian of Example \ref{example:lf_hamiltonian} in one dimension. We suppose that $H$ satisfies the following conditions.
\begin{itemize}
\item[(H1')] There exist constants $L_H^x, C_H^x \ge 0$ such that
\begin{equation}
|H(t, x, p) - H(t, y, p)| \le (L_H^x |p|+C_H^x)|x-y|
\end{equation}
for all $t \in [0, T], x, y \in \T$ and $p \in \R$.
\item[(H2')] For every $R \ge 0$, there exists a constant $L_H^p(R) \ge 0$ such that
\begin{equation}
|H(t, x, p) - H(t, x, q)| \le L_H^p(R) |p-q|
\end{equation}
for all $(t, x) \in \bar{Q}$ and $p, q \in \R$ with $|p|, |q| \le R$.
\end{itemize}
Since the viscosity term is independent of $x$, (H1) holds in one dimension with $L_{\mathcal{H}}^x = L_H^x$ and $C_{\mathcal{H}}^x = C_H^x$. In any dimension, let $L_H^p(R)$ be a Lipschitz bound for $H(t, x, \cdot)$ on $[-R, R]^d$ in the Euclidean norm, uniform in $(t, x)\in\bar{Q}$. The vector of averaged slopes and each difference $(b_k-a_k)/2$ have Lipschitz constant at most one in the Euclidean norm. Thus (H2) holds with $L_{\mathcal{H}}^p(R) = L_H^p(R) + d\theta$. 
\end{rem}

\begin{rem}
The Lipschitz continuity assumptions stated above are the least restrictive conditions needed for the discussion in Sections \ref{sec:proof_main_thm1} and \ref{sec:proof_main_thm2}. If one assumes the existence of smooth solutions of \eqref{HJB_eq} as in Theorem \ref{main_thm2}, further regularity assumptions would be required.
\end{rem}

Suppose now that the Lagrangian $L$ is given. The constants in (H1) and (H2) depend on the choice of numerical Hamiltonian. For the LF-type numerical Hamiltonian of Example \ref{example:lf_hamiltonian}, let us check that these constants and the Lipschitz bound needed in the CFL condition \eqref{ineq:monotone_cond} can be estimated from $L$ once $\theta$ is fixed.

\begin{prop}
\label{prop:lf_lagrangian_given}
Consider the LF-type numerical Hamiltonian of Example \ref{example:lf_hamiltonian} with $\theta>0$ and $H$ given by \eqref{eq:Lagrangian_and_Hamiltonian}. Let $L : \bar{Q} \times \R^d \to \R$ be continuous and differentiable in $(x, v)$. Assume that $L(t, x, \cdot)$ is $\mu$-strongly convex for some $\mu > 0$ independent of $(t, x)$, and that
$$
M := \sup_{(t, x) \in \bar{Q}} |\nabla_v L(t, x, 0)| < \infty, \qquad |\nabla_x L(t, x, v)| \le c_1 + c_2 |v|
$$
for all $(t, x, v)$ and some $c_1, c_2 \ge 0$. In the spatial bound $|H(t, x, p) - H(t, y, p)| \le (L_H^x |p| + C_H^x) |x-y|$ for $p \in \R^d$ and the Lipschitz bound in $p$ on $[-R, R]^d$ for $R \ge 0$, one may take
$$
L_H^x = \frac{c_2}{\mu}, \qquad C_H^x = c_1 + \frac{c_2 M}{\mu}, \qquad L_H^p(R) = \frac{M + \sqrt{d} R}{\mu}.
$$
The corresponding constants in (H1) and (H2) may be chosen as $L_{\mathcal{H}}^x = \sqrt{d} L_H^x, C_{\mathcal{H}}^x = C_H^x$, and $L_{\mathcal{H}}^p(R) = L_H^p(R) + d\theta$.
\end{prop}

\begin{proof}[Proof of Proposition \ref{prop:lf_lagrangian_given}]
Fix $t \in [0, T]$. By strong convexity, the function $v \mapsto L(t, x, v) + p \cdot v$ is coercive and has a unique minimizer $v_{x, p}$ on $\R^d$. The optimality condition gives $\nabla_v L(t, x, v_{x, p}) = -p$. Applying strong monotonicity of $\nabla_v L$ at $v_{x, p}$ and $0$, we obtain
$$
\mu |v_{x, p}|^2 \le (-p - \nabla_v L(t, x, 0)) \cdot v_{x, p} \le (|p| + M) |v_{x, p}|.
$$
Hence $|v_{x, p}| \le (M + |p|)/\mu$. By \eqref{eq:Lagrangian_and_Hamiltonian}, we have $H(t, x, p) = -p \cdot v_{x, p} - L(t, x, v_{x, p})$. Using the same control at $(y, p)$ and at $(x, q)$, and applying the bound on $\nabla_x L$ in the first inequality, we obtain
\begin{gather*}
H(t, x, p) - H(t, y, p) \le L(t, y, v_{x, p}) - L(t, x, v_{x, p}) \le (c_1 + c_2 |v_{x, p}|) |x-y|, \\
H(t, x, p) - H(t, x, q) \le (q-p) \cdot v_{x, p}.
\end{gather*}
Interchanging $x$ and $y$ in the first inequality and using the bound on the minimizer gives
$$
|H(t, x, p) - H(t, y, p)| \le \left[c_1 + \frac{c_2}{\mu} (M + |p|)\right] |x-y|.
$$
For $p, q \in [-R, R]^d$, both $|v_{x, p}|$ and $|v_{x, q}|$ are bounded by $(M + \sqrt{d} R)/\mu$. Interchanging $p$ and $q$ in the second inequality therefore gives the stated bound in $p$.

In Example \ref{example:lf_hamiltonian}, the viscosity term is independent of $x$, as in Remark \ref{rem:assum_Hamitlonian_itself}. Writing $\bsym{a} = ((a_k, b_k))_{k=1}^d$, we have $|(a_k+b_k)/2| \le \|\bsym{a}\|$ for each $k$, so the Euclidean norm of the averaged slope is at most $\sqrt{d} \|\bsym{a}\|$. This gives the constants in (H1), in particular $L_{\mathcal{H}}^x = L_H^x$ when $d=1$. The bound in (H2) follows from the same remark.
\end{proof}

\subsection{Viscosity Solutions}

The concept of viscosity solutions was introduced around 1983 by Crandall and Lions as a notion of weak solutions for HJ equations \cite{CEL84, CL83}. While the main focus of this paper is on the case where a sufficiently smooth classical solution to the HJB equation exists, we also deal with viscosity solutions in this paper. Then, we briefly recall the minimal definitions needed here. For the definition in more general settings, see, for example, \cite{CIL92, I13}.

\begin{definition}
An upper semicontinuous (resp. lower semicontinuous) function $u:\bar{Q} \to \R$ is said to be a \emph{viscosity subsolution} (resp. \emph{viscosity supersolution}) of \eqref{HJB_eq} if, for any $(\bar{t}, \bar{x})\in Q$ and $\phi \in \mathcal{C}^{1, 2}(Q)$ such that $u-\phi$ has a local maximum (resp. minimum) at $(\bar{t}, \bar{x})$, one has
\begin{equation*}
-\del_t \phi(\bar{t}, \bar{x}) - \nu \Delta \phi(\bar{t}, \bar{x}) + H\left(\bar{t}, \bar{x}, \nabla\phi(\bar{t}, \bar{x})\right) \le 0
\quad
(\text{resp. $\ge 0$}), 
\end{equation*}
and $u(T, x) \le u_T(x)$ (resp. $u(T, x) \ge u_T(x)$) for all $x\in\mathbb{T}^d$.
At $\bar{t}=0$, the local extremum is taken relative to $Q$, and $\del_t\phi(0, \bar{x})$ denotes the right time derivative.

Moreover, a continuous function $u : \bar{Q} \to \R$ is said to be a \emph{viscosity solution} of \eqref{HJB_eq} if $u$ is both a viscosity subsolution and a viscosity supersolution of \eqref{HJB_eq}.
\end{definition}

\begin{rem}
By a classical argument, as mentioned for example in \cite{I13}, one may assume that $(\bar{t}, \bar{x})$ is a strict local maximum (minimum) of $u-\phi$ and that $u(\bar{t}, \bar{x})-\phi(\bar{t}, \bar{x}) = 0$ without loss of generality. Moreover, the test function $\phi$ may be taken smooth. A cutoff around the contact point then allows us to take $\phi \in \mathcal{C}^{\infty}(\bar{Q})$.
\end{rem}

We assume the following comparison principle holds:

\begin{assum}[\emph{Comparison Principle}]
\label{assum:comparison_principle}
Let $u_1 : \bar{Q} \to \R$ and $u_2 : \bar{Q} \to \R$ be a viscosity subsolution and a viscosity supersolution to \eqref{HJB_eq}, respectively. Then, one has $u_1 \le u_2$ on $Q$, including at $t=0$.
\end{assum}

In this paper, we do not go into a detailed discussion of whether this comparison principle holds. However, by identifying functions on the torus $\T^d$ with their natural extensions to $\R^d$, one may be able to rely on existing results concerning the whole-space setting. For example, such cases are treated in \cite{BC97, CIL92}.

We notice here that the comparison principle gives uniqueness whenever a viscosity solution of \eqref{HJB_eq} exists. Indeed, suppose that there are two viscosity solutions $u_1$ and $u_2$ of \eqref{HJB_eq}. Since each is both a viscosity subsolution and a viscosity supersolution, the comparison principle yields $u_1 \le u_2$ and $u_2 \le u_1$. Therefore, $u_1 = u_2$, and the uniqueness follows. On the other hand, the existence of a viscosity solution can be obtained by an argument similar to the proof of Theorem \ref{main_thm3} in Section \ref{sec:proof_main_thm2}, namely a half-relaxed limits argument \cite{BC97, BS91, CCDS23, CS14}.

\section{Proposed Scheme and Its Construction}
\label{sec:prop_scheme}

In this section, we explain how to construct our proposed scheme for the HJB equation.

In this paper, given an operator $G : \mathcal{B}(\mathcal{G}_{\Delta x}) \times \Lambda_t \times \Lambda_x^d \to \R$, we consider schemes of the form:
\begin{equation}
\begin{dcases}
U_{n-1, i} = G(U_{n, \cdot}, n, i) & (n = N_t, N_t-1, \dots, 1, i \in \Lambda_x^d), \\
U_{N_t, i} = u_T(x_i) &(i \in \Lambda_x^d).
\end{dcases}
\end{equation}

Before proceeding to the construction of the scheme, we first introduce a terminology concerning monotonicity of the operator $G$.

\begin{definition}
\label{def:conditional_monotonicity_scheme}
For a constant $R \ge 0$, we define
$$
X_R := \left\{\phi \in \mathcal{B}(\mathcal{G}_{\Delta x}) ; \left|\frac{\phi_{i+e_k} - \phi_i}{\Delta x}\right| \le R\ (\forall i \in \Lambda_x^d, k =1, 2, \dots, d)\right\}.
$$
(The same notation will be used hereafter.) We say that $G$ is \emph{monotone} on $X_R$ if for any $\phi, \psi \in X_R$, it holds that
\begin{equation}
\phi \le \psi \implies G(\phi, n, i) \le G(\psi, n, i)
\end{equation}
for any $(n, i) \in \Lambda_t \times \Lambda_x^d$.
\end{definition}

In the present framework, difference quotients appear in the scheme as approximations of derivatives $\nabla u$ in the Hamiltonian $H$. Therefore, unlike the SL scheme, one cannot in general obtain a scheme that is monotone without any restrictions (see also the arguments in Examples \ref{example:approx_derivative1}, \ref{example:approx_derivative2}, \ref{example:num_Hamilonian1}, and \ref{example:num_Hamilonian2}). This is why we consider restrictive monotonicity in the above sense.

\subsection{Proposed Scheme Based on a Semi-Lagrangian-Type Approximation}
\label{subsec:prop_scheme}

We now state the numerical scheme proposed in this paper. 
The derivation of the scheme will be given in Subsection \ref{subsec:derivation_scheme}.

Our proposed scheme is given as follows: let $\boldsymbol{l} =(l_1, \dots, l_d)$ and $\boldsymbol{m} =(m_1, \dots, m_d)$, where $l_k, m_k\in\Z_{\ge 0}$ for $k =1, \dots, d$. Let $\mathcal{H} : \bar{Q} \times \prod\limits_{k =1}^d \R^{l_k+m_k+1} \to \R$ be a consistent numerical Hamiltonian of $H$. Let us take a parameter $\lambda \in (0, 1)$. For $\phi \in \mathcal{B}(\mathcal{G}_{\Delta x})$, we define
\begin{subequations}
\label{definition_Glambda}
\begin{align}
G_{\lambda}^1(\phi, n, i) &:= (1-\lambda) \phi_i - \Delta t \mathcal{H}\left(t_n, x_i, \mathcal{D}_1 \phi_i, \mathcal{D}_2 \phi_i, \dots, \mathcal{D}_d \phi_i\right), \\
G_{\lambda}^2(\phi, n, i) &:= \frac{\lambda}{2d} \sum_{k =1}^d \sum_{s =\pm1} \mathcal{I}[\phi]\left(x_i + s \sqrt{\frac{2 d \nu \Delta t}{\lambda}} e_k\right), \\
G_{\lambda}(\phi, n, i) &:= G_{\lambda}^1(\phi, n, i) + G_{\lambda}^2(\phi, n, i)
\end{align}
\end{subequations}
for $(n, i) \in \Lambda_t \times \Lambda_x^d$. Then, we compute the approximate solution $U^{\lambda}_{n, i}$ of $u(t_n, x_i)$ by
\begin{equation}
\label{prop_scheme}
\begin{dcases}
U^{\lambda}_{n-1, i} = G_{\lambda}(U^{\lambda}_{n, \cdot}, n, i) & (n = N_t, N_t-1, \dots, 1, i \in \Lambda_x^d), \\
U^{\lambda}_{N_t, i} = u_T(x_i) &(i \in \Lambda_x^d).
\end{dcases}
\end{equation}
The proposed scheme admits several variants depending on the choice of the numerical Hamiltonian $\mathcal{H}$. For specific choices, see Examples \ref{example:lf_hamiltonian} and \ref{example:upwind_hamiltonian}.

In the definition, for the sake of convenience in the subsequent analysis, we decompose the operator $G_{\lambda}$ into $G_{\lambda}^1$ and $G_{\lambda}^2$; $G_{\lambda}^1$ is monotone only under certain conditions, and $G_{\lambda}^2$ is monotone without any additional conditions. We mention that if one sets $G_{\lambda}^2 \equiv 0$ when $\lambda = 0$, our proposed scheme reduces to the scheme introduced by Crandall and Lions \cite{CL84}. (In this case, since the contribution of $G_{\lambda}^2$ vanishes, the scheme cannot be applied to the second-order case.) From this viewpoint, the proposed scheme can be understood as a certain extension of the scheme in \cite{CL84}.

Moreover, the proposed scheme \eqref{prop_scheme} may be regarded as having a certain \emph{differenced form}. (Strictly speaking, this is different from the differenced form mentioned in \cite{CL84}, because of the presence of $G_{\lambda}^2$.) Indeed, the proposed scheme possesses several characteristic properties of schemes having differenced form, such as the commutation with the addition of constants and the nonexpansiveness (see Lemma \ref{lem:properties_of_G_lambda}). These properties play a crucial role in proving the Lipschitz continuity of the approximate solutions and the convergence of the scheme.

We mention that the linear interpolation term appearing in $G_{\lambda}^2$ is motivated by the following approximation:
\begin{equation}
\label{eq:approx_derivative}
\phi(x) + \Delta t \alpha \cdot \nabla \phi(x) + \Delta t \nu \Delta \phi(x) \approx \frac{1}{2d} \sum_{k =1}^d \sum_{s = \pm 1} \phi\left(x + \alpha \Delta t + s \sqrt{2 d \nu \Delta t} e_k\right), 
\end{equation}
where $\alpha \in \R^d$. The validity of the approximation \eqref{eq:approx_derivative}, including in higher dimensions, follows from a straightforward application of Taylor's theorem.

The idea underlying this approximation of the diffusion term is inspired by the discretization used in SL schemes. Indeed, the SL scheme can be recovered from the approximation formula \eqref{eq:time_discretized_HJB}, introduced later in Subsection \ref{subsec:derivation_scheme} in the discretization of the HJB equation, by rewriting the Hamiltonian in terms of the Lagrangian (recall the relation \eqref{eq:Lagrangian_and_Hamiltonian}) and applying the approximation \eqref{eq:approx_derivative}. For this reason, we refer to \eqref{eq:approx_derivative} as an \emph{SL-type approximation} below.

\subsection{Construction of the Proposed Scheme}
\label{subsec:derivation_scheme}

In this subsection, we explain how the proposed scheme \eqref{prop_scheme} is derived. We restrict ourselves, for simplicity, to the following one-dimensional HJB equation:
\begin{equation}
\label{1dHJB_eq}
\begin{dcases}
-\del_t u - \nu \del_x^2 u + H(t, x, \del_x u) = 0 & \text{in } Q = [0, T) \times \T, \\
u(T, \cdot) = u_T & \text{in } \T.
\end{dcases}
\end{equation}
In what follows, in order to explain the construction of the scheme, we temporarily assume the existence of a sufficiently smooth solution to \eqref{1dHJB_eq}. First of all, by applying the backward difference quotient to $\del_t u(t, x)$, \eqref{1dHJB_eq} can be time-discretized at the grid point $(t, x) = (t_n, x_i)$ as follows:
\begin{align}
\label{eq:time_discretized_HJB}
u(t_{n-1}, x_i) &\approx u(t_n, x_i) + \Delta t \nu \del_x^2 u(t_n, x_i) - \Delta t H(t_n, x_i, \del_x u(t_n, x_i))\\
&\approx u(t_n, x_i) + \Delta t \nu \del_x^2 u(t_n, x_i) - \Delta t \mathcal{H}\left(t_n, x_i, \delta_{-l} u(t_n, x_{i}), \delta_{-l+1} u(t_n, x_{i}), \dots, \delta_{m} u(t_n, x_{i})\right), \notag
\end{align}
where $\mathcal{H}$ is a consistent numerical Hamiltonian of $H$, with $l, m \in \Z_{\ge 0}$. We also recall that
$$
\delta_r u(t_n, x_i) = \frac{u(t_n, x_{i+r+1}) - u(t_n, x_{i+r})}{\Delta x}.
$$

Therefore, the only remaining issue in constructing the scheme is how to approximate the second-order derivative term $\del_x^2 u(t_n, x_i)$. Let us observe two possible approximations of the second-order derivative and the difficulties they entail. In both examples, we use the LF-type numerical Hamiltonian of Example \ref{example:lf_hamiltonian} in one dimension. Given a bound $R>0$ on the discrete slopes, we take $\theta \ge L_H^p(R)$. With this choice, $\mathcal{H}$ is nondecreasing in $a$ and nonincreasing in $b$ for $a, b\in[-R, R]$.

\begin{example}
\label{example:approx_derivative1}
Using the centered second difference for the diffusion term in \eqref{eq:time_discretized_HJB} gives the update
\begin{align}
\label{scheme:ex1}
\widetilde{G}_1(\phi, n, i)
&:= \left(1-\frac{2\nu\Delta t}{(\Delta x)^2}-\frac{\theta\Delta t}{\Delta x}\right)\phi_i +\left(\frac{\nu\Delta t}{(\Delta x)^2}+\frac{\theta\Delta t}{2\Delta x}\right)(\phi_{i+1}+\phi_{i-1}) -\Delta t H\left(t_n, x_i, \frac{\phi_{i+1}-\phi_{i-1}}{2\Delta x}\right).
\end{align}
Fix $R>0$ and let $\phi, \psi\in X_R$ satisfy $\phi\le\psi$. Set $d_j:=\phi_j-\psi_j\le0$. The centered slope of each grid function is the average of two adjacent slopes and lies in $[-R, R]$. By the Lipschitz bound for $H$ in $p$, the difference of the contributions $-\Delta t\mathcal{H}$ to the two updates is bounded above by
\begin{equation}
\label{ineq:monotonicity_cond_ex1}
\frac{\theta\Delta t}{2\Delta x}(d_{i+1}-2d_i+d_{i-1})
+\frac{\Delta t L_H^p(R)}{2\Delta x}|d_{i+1}-d_{i-1}|
\le -\frac{\theta\Delta t}{\Delta x}d_i.
\end{equation}
Here we used $|d_{i+1}-d_{i-1}|\le -(d_{i+1}+d_{i-1})$ and $\theta\ge L_H^p(R)$. Adding the centered diffusion and identity contributions gives
$$
\widetilde{G}_1(\phi, n, i)-\widetilde{G}_1(\psi, n, i)
\le \left(1-\frac{2\nu\Delta t}{(\Delta x)^2}-\frac{\theta\Delta t}{\Delta x}\right)d_i +\frac{\nu\Delta t}{(\Delta x)^2}(d_{i+1}+d_{i-1}).
$$
Thus a sufficient condition for monotonicity on $X_R$ is
\begin{equation}
\label{eq:CFL_example1}
\frac{2\nu\Delta t}{(\Delta x)^2}+\frac{\theta\Delta t}{\Delta x}\le1.
\end{equation}
This imposes the parabolic restriction $\Delta t=\mathcal{O}((\Delta x)^2)$. In computation, $R$ must bound the discrete slopes of the numerical solution a priori. An available bound such as that in Theorem \ref{main_thm1} (i) may be large. If this leads to a large $L_H^p(R)$, the required numerical viscosity $\theta$ further reduces the admissible time step and can substantially increase the number of steps.
\end{example}

\begin{example}
\label{example:approx_derivative2}
We now approximate the value plus the diffusion term in \eqref{eq:time_discretized_HJB} by an SL average using \eqref{eq:approx_derivative} with zero drift. With the LF-type numerical Hamiltonian of Example \ref{example:lf_hamiltonian}, the update is
\begin{align}
\label{scheme:ex2}
\widetilde{G}_2(\phi, n, i) &:= \frac{1}{2}\sum_{s=\pm1}\mathcal{I}[\phi](x_i+s\sqrt{2\nu\Delta t}) +\frac{\theta\Delta t}{2\Delta x}(\phi_{i+1}-2\phi_i+\phi_{i-1}) -\Delta t H\left(t_n, x_i, \frac{\phi_{i+1}-\phi_{i-1}}{2\Delta x}\right).
\end{align}
For $\phi, \psi$ and $d_j$ as in Example \ref{example:approx_derivative1}, write
$\eta_j:=\frac12\sum_{s=\pm1}\beta_j(x_i+s\sqrt{2\nu\Delta t})$ for the nonnegative interpolation weights. Applying \eqref{ineq:monotonicity_cond_ex1} gives
$$
\widetilde{G}_2(\phi, n, i)-\widetilde{G}_2(\psi, n, i)
\le \left(\eta_i-\frac{\theta\Delta t}{\Delta x}\right)d_i
 +\sum_{j\ne i}\eta_j d_j.
$$
It suffices that the central weight $\eta_i$ offset the negative contribution $-\theta\Delta t/\Delta x$ from numerical viscosity. When $\sqrt{2\nu\Delta t}\le\Delta x$, the displaced points lie in the cells adjacent to $x_i$, so linear interpolation gives $\eta_i=1-\sqrt{2\nu\Delta t}/\Delta x$. Consequently, a sufficient condition for monotonicity on $X_R$ is
\begin{equation}
\label{eq:CFL_example2}
\sqrt{2\nu\Delta t}+\theta\Delta t\le\Delta x.
\end{equation}
When the displaced points lie outside the support of the central basis function $\beta_i$, $\eta_i=0$. A sufficiently small increase of the central value of a constant grid function stays in $X_R$ and decreases the update. The restriction \eqref{eq:CFL_example2} again imposes $\Delta t=\mathcal{O}((\Delta x)^2)$.

The interpolation error is typically $\mathcal{O}((\Delta x)^2)$ for smooth functions and may be only $\mathcal{O}(\Delta x)$ under weaker regularity. Dividing by $\Delta t$ in the consistency analysis gives contributions of order $\mathcal{O}((\Delta x)^2/\Delta t)$ or $\mathcal{O}(\Delta x/\Delta t)$, respectively, as in the consistency and error estimates for SL schemes in \cite[Corollaries 5.1 and 7.3]{DJ13}. See also \cite{FF14}. These bounds do not, in general, imply convergence under the parabolic time-step restriction.
\end{example}

These examples show that standard explicit discretizations of the second-order derivative may impose a restrictive parabolic relation between the temporal and spatial mesh sizes. The standard centered difference approximation requires $\Delta t = \mathcal{O}((\Delta x)^2)$ to ensure monotonicity. By contrast, the diffusion approximation based on the SL-type approximation \eqref{eq:approx_derivative} is monotone without any coupling condition between $\Delta t$ and $\Delta x$. Nevertheless, when this approximation is combined with the LF-type numerical Hamiltonian of Example \ref{example:lf_hamiltonian}, a parabolic restriction of the form $\Delta t = \mathcal{O}((\Delta x)^2)$ reappears. As discussed above, such a restriction is also poorly balanced with the usual interpolation-error estimates.

The unconditional monotonicity of the diffusion approximation in \eqref{eq:approx_derivative} is nevertheless an important property. In particular, it plays a central role in relaxing conditions on splitting parameters in SL schemes. To understand why this advantage is lost in the present setting, let us revisit the monotonicity argument in Example \ref{example:approx_derivative2}. The obstruction arises from the dependence of the numerical viscosity term on the value $\phi_i$ at the central node. More precisely, the centered-gradient term
$$
H\left(t_n, x_i, \frac{\phi_{i+1}-\phi_{i-1}}{2\Delta x}\right)
$$
does not depend on $\phi_i$, whereas the artificial-viscosity term contributes the negative coefficient $-\theta\Delta t/\Delta x$ to $\phi_i$. Consequently, monotonicity with respect to the central component can be recovered only if the interpolation term provides a sufficiently large positive weight $\eta_i$, leading to the condition $\eta_i \ge \frac{\theta \Delta t}{\Delta x}$.

This observation suggests that, rather than relying entirely on the SL-type approximation \eqref{eq:approx_derivative} to compensate for the negative central-node contribution of the numerical Hamiltonian, one should introduce a separate positive contribution associated with $\phi_i$. Accordingly, we consider the following approximation: taking a parameter $\lambda \in (0, 1)$, we approximate \eqref{1dHJB_eq} as
\begin{align*}
u(t_{n-1}, x_i) &\approx u(t_n, x_i) + \Delta t \nu \del_x^2 u(t_n, x_i) - \Delta t H(t_n, x_i, \del_x u(t_n, x_i))\\
&= (1-\lambda) u(t_n, x_i) + \lambda \left[u(t_n, x_i) + \frac{\Delta t \nu}{\lambda} \del_x^2 u(t_n, x_i)\right] - \Delta t H(t_n, x_i, \del_x u(t_n, x_i))\\
&\approx (1-\lambda) u(t_n, x_i) + \underbrace{\frac{\lambda}{2} \sum_{s = \pm 1} \mathcal{I}[u(t_n)]\left(x_i + s \sqrt{\frac{2 \nu \Delta t}{\lambda}}\right)}_{(1)}\\
&\qquad - \Delta t \mathcal{H}\left(t_n, x_i, \frac{u(t_n, x_{i-l+1}) - u(t_n, x_{i-l})}{\Delta x}, \dots, \frac{u(t_n, x_{i+m+1}) - u(t_n, x_{i+m})}{\Delta x}\right).
\end{align*}
We define $G_{\lambda}^2$ as the part corresponding to approximation (1), and collect the remaining terms in $G_{\lambda}^1$. This gives our proposed scheme $G_{\lambda} = G_{\lambda}^1+G_{\lambda}^2$ in \eqref{prop_scheme}.

This approximation may seem to be somewhat unusual; however, without introducing the parameter $\lambda$, it becomes difficult to ensure monotonicity, as seen in Example \ref{example:approx_derivative2}. As will be seen in Examples \ref{example:num_Hamilonian1} and \ref{example:num_Hamilonian2}, this approximation allows us to obtain a scheme whose monotonicity can be ensured more easily by choosing an appropriate numerical Hamiltonian.

\subsection{Monotonicity Conditions for the Proposed Scheme}
\label{subsec:Examples_num_Hamiltonians}

For $R\ge 0$, we derive sufficient conditions for the proposed scheme \eqref{prop_scheme} to be monotone on $X_R$ for each of the two numerical Hamiltonians.

\begin{example}
\label{example:num_Hamilonian1}
In the LF-type numerical Hamiltonian of Example \ref{example:lf_hamiltonian}, we take
\begin{equation}
\label{eq:lf_viscosity}
\theta = \frac{1-\lambda}{d}\frac{\Delta x}{\Delta t}.
\end{equation}
With this choice of $\theta$, we obtain
$$
G_\lambda^1(\phi, n, i) =\frac{1-\lambda}{2d}\sum_{k=1}^d(\phi_{i+e_k}+\phi_{i-e_k})-\Delta t H(t_n, x_i, D^0\phi_i) \qquad \left(D^0\phi_i:=\left(\frac{\phi_{i+e_k}-\phi_{i-e_k}}{2\Delta x}\right)_{k=1}^d\right).
$$
By Remark \ref{rem:assum_Hamitlonian_itself} and \eqref{eq:lf_viscosity}, one may take $L_{\mathcal{H}}^p(R) = L_H^p(R) + (1-\lambda)\Delta x/\Delta t$ in (H2).
The scheme is monotone on $X_R$ under the CFL condition
\begin{equation}
\label{ineq:monotone_cond}
d\, \frac{\Delta t}{\Delta x}L_H^p(R)\le 1-\lambda .
\end{equation}
Indeed, for $\phi, \psi\in X_R$ with $\phi\le\psi$, let $w=\phi-\psi$. Both centered gradients are in $[-R, R]^d$. Since $w\le0$, the triangle inequality gives
$$
|D^0\phi_i-D^0\psi_i|
\le \frac{1}{2\Delta x}\sum_{k=1}^d |w_{i+e_k}-w_{i-e_k}|
\le -\frac{1}{2\Delta x}\sum_{k=1}^d(w_{i+e_k}+w_{i-e_k}).
$$
Thus $G_\lambda^1(\phi, n, i)-G_\lambda^1(\psi, n, i)$ is bounded above by
$$
\left(\frac{1-\lambda}{2d}-\frac{\Delta t}{2\Delta x}L_H^p(R)\right)
\sum_{k=1}^d(w_{i+e_k}+w_{i-e_k}), 
$$
which is nonpositive under \eqref{ineq:monotone_cond}. The diffusion part $G_\lambda^2$ also preserves order. For each fixed $d$, the CFL condition permits time steps proportional to $\Delta x$ and is independent of the diffusion coefficient $\nu$.
\end{example}

\begin{example}
\label{example:num_Hamilonian2}
We use the upwind numerical Hamiltonian of Example \ref{example:upwind_hamiltonian} and assume that $H$ is differentiable. Then $H'(p)(p-p_0)\ge 0$ for all $p\in\R$. Putting $\alpha := \frac{\phi_i - \phi_{i-1}}{\Delta x}$ and $\beta := \frac{\phi_{i+1} - \phi_i}{\Delta x}$ in the definition of $G_{\lambda}^1$ in \eqref{definition_Glambda}, we have
$$
\frac{\del G_{\lambda}^1(\phi, n, i)}{\del \phi_j} = \begin{dcases}
- \frac{\Delta t}{\Delta x} \frac{\del \mathcal{H}}{\del b}(\alpha, \beta) & (j = i+1), \\
1-\lambda - \frac{\Delta t}{\Delta x} \left[\frac{\del \mathcal{H}}{\del a}(\alpha, \beta)-\frac{\del \mathcal{H}}{\del b}(\alpha, \beta)\right] & (j = i), \\
\frac{\Delta t}{\Delta x} \frac{\del \mathcal{H}}{\del a} (\alpha, \beta) & (j = i-1), \\
0 & otherwise.
\end{dcases}
$$
We note here that
$$
\frac{\del \mathcal{H}}{\del a}(a, b) = \begin{dcases} H'(a) \ge 0 & (a \ge p_0), \\
0 & (a < p_0), \end{dcases}
\qquad
\frac{\del \mathcal{H}}{\del b}(a, b) = \begin{dcases} H'(b) \le 0 & (b \le p_0), \\
0 & (b > p_0). \end{dcases}
$$
Hence, for a given $R>0$, if $\Delta t$ and $\Delta x$ satisfy
$$
\frac{\Delta t}{\Delta x} \left(\sup_{|p| \le R} |H'(p)|\right) \le \frac{1-\lambda}{2}, 
$$
then $\del G_{\lambda}^1(\phi, n, i)/\del \phi_j \ge 0$. Thus, $G_{\lambda}$ is monotone on $X_R$.

We note, in this example as well, the monotonicity condition permits $\Delta t=\mathcal{O}(\Delta x)$ and is independent of the diffusion coefficient $\nu$.
\end{example}

\section{Main Results}
\label{sec:main_result}

In this section, we present the main results for the proposed scheme \eqref{prop_scheme}. Throughout this section, we write $U^{\lambda} = (U^{\lambda}_{n, i})_{(n,i)\in\Lambda_t\times\Lambda_x^d}$ for the approximate solution to $u(t_n, x_i)$ computed by this scheme.

We begin by presenting Lipschitz estimates on the grid and a uniform $L^\infty$-bound for $U^\lambda$.

\begin{theorem}
\label{main_thm1}
Let
\begin{equation}
\label{eq:K0_def}
R_0:= \begin{dcases*}
e^{T L_{\mathcal{H}}^x} L_{u_T} + \frac{C_{\mathcal{H}}^x}{L_{\mathcal{H}}^x} \left(e^{T L_{\mathcal{H}}^x}-1\right) & if $L_{\mathcal{H}}^x > 0$, \\
L_{u_T}+TC_{\mathcal{H}}^x & if $L_{\mathcal{H}}^x = 0$,
\end{dcases*}
\end{equation}
and
\begin{equation}
M_0 := \|u_T\|_{L^{\infty}(\T^d)} + T \|H(\cdot, \cdot, 0)\|_{L^{\infty}(Q)}.
\end{equation}
Let $\lambda \in (0, 1)$ and assume that $G_{\lambda}$ is monotone on $X_{R_0}$ (see Definition \ref{def:conditional_monotonicity_scheme} for the definition of $X_R$). Then, we have:
\begin{itemize}
\item[(i)] (A priori bound for the Lipschitz constant) For all $(n, i) \in \Lambda_t \times \Lambda_x^d$ and $k =1, 2, \dots, d$, 
$$
\left|\frac{U^{\lambda}_{n, i+e_k} - U^{\lambda}_{n, i}}{\Delta x}\right| \le R_0.
$$
\item[(ii)] (Uniform boundedness) $\|U^{\lambda}\|_{\infty} \le M_0$.
\end{itemize}
\end{theorem}

The same spatial Lipschitz estimate holds for a viscosity solution $u$ of (\ref{HJB_eq}), with the constant $R_0$ from Theorem \ref{main_thm1}:

\begin{theorem}
\label{main_thm4}
Assume that (\ref{HJB_eq}) admits a viscosity solution $u$. Let $R_0$ be defined by \eqref{eq:K0_def}. Then, $u$ is Lipschitz continuous in $x$. Moreover,
$$
L_u^x := \sup_{t \in [0, T]} \left(\sup_{\substack{x, y \in \T^d\\x\neq y}} \frac{|u(t, x) - u(t, y)|}{|x-y|}\right) \le R_0.
$$
\end{theorem}

\begin{note}
\label{note:eapriori_stimate_HJBsol}
This Lipschitz property will also be needed for the proof of the main results stated below.

We also note that, although it is not needed for the main result below, the same constant $M_0$ as in Theorem \ref{main_thm1} yields the bound $\|u\|_{L^{\infty}(Q)} \le M_0$. Indeed, the functions
$$
u_{\pm}(t, x) := \pm \left[\|u_T\|_{L^{\infty}(\T^d)} + (T-t)\|H(\cdot, \cdot, 0)\|_{L^{\infty}(Q)}\right]
$$
are a supersolution and a subsolution of \eqref{HJB_eq}, respectively. Hence, by the comparison principle in Assumption \ref{assum:comparison_principle}, $u_- \le u \le u_+$, and therefore $|u(t, x)| \le M_0$.
\end{note}

We first give an error estimate for smooth solutions and its specialization to the LF-type numerical Hamiltonian of Example \ref{example:lf_hamiltonian}.

\begin{theorem}
\label{main_thm2}
Suppose that $u_T\in\mathcal{C}^{2+\eta}(\T^d)$ and that \eqref{HJB_eq} has a classical solution $u\in\mathcal{C}^{1+\frac{\eta}{2}, 2+\eta}(\bar{Q})$ for some $\eta\in(0, 1]\cup\{2\}$. Fix $\lambda\in(0, 1)$ and let $R_0$ be given by \eqref{eq:K0_def}.
\begin{itemize}
\item[(1)] If $G_\lambda$ is monotone on $X_{R_0}$, then
$$
\|U^\lambda-u\|_\infty
\le C\left\{\frac{(\Delta x)^2}{\Delta t}
+L_{\mathcal H}^p(R_0)\Delta x
+\left[1+\nu\left(\frac{\nu}{\lambda}\right)^{\frac{\eta}{2}}\right](\Delta t)^{\frac{\eta}{2}}\right\}, 
$$
where $C>0$ depends only on $d$, $T$, $\eta$, the stencil and the regularity bounds for $u$.
\item[(2)] Take the LF-type numerical Hamiltonian of Example \ref{example:lf_hamiltonian} with $\theta$ given by \eqref{eq:lf_viscosity}. If
\begin{equation}
\label{ineq:monotone_cond1}
d\, \frac{\Delta t}{\Delta x}L_H^p(R_0)\le 1-\lambda, 
\end{equation}
then the estimate in (1) holds.
\end{itemize}
\end{theorem}

The proofs of Theorems \ref{main_thm1}, \ref{main_thm4} and \ref{main_thm2} are given in Section \ref{sec:proof_main_thm1}.

\begin{rem}
\label{rem:main_thm2}
\begin{itemize}
\item[(i)] In Theorem \ref{main_thm2}(2), take $\Delta t=c\Delta x$ with fixed $c>0$ satisfying \eqref{ineq:monotone_cond1}. For the LF-type numerical Hamiltonian of Example \ref{example:lf_hamiltonian}, the choice \eqref{eq:lf_viscosity} allows us to take $L_{\mathcal H}^p(R_0)=L_H^p(R_0)+(1-\lambda)/c$ (Example \ref{example:num_Hamilonian1}). Thus the first two terms in the error bound are both $\mathcal{O}(\Delta x)$, and we obtain
$$
\|U^{\lambda} - u\|_{\infty} = \mathcal{O}\left((\Delta x)^{\frac{\eta}{2}}\right).
$$
In particular, the error is of first order in $\Delta x$ when $\eta=2$.
\item[(ii)] For fixed $\lambda$ and fixed problem data other than $\nu$, the CFL condition \eqref{ineq:monotone_cond1} allows the same $c$ for all $\nu>0$. The constant in the error bound, however, depends on the regularity of $u$ and need not be uniform as $\nu\to0$.
\item[(iii)] Decreasing $\lambda$ relaxes \eqref{ineq:monotone_cond1} but increases the factor $\nu(\nu/\lambda)^{\eta/2}$ in the error bound. For $0<\nu<1$, this factor equals $\nu$ if $\lambda=\nu$. When $\eta=2$, taking $\lambda=\nu^2$ relaxes the CFL condition further while keeping this factor equal to one.
\end{itemize}
\end{rem}

\begin{note}
If we further impose additional assumptions such as the strong convexity of the Lagrangian $L$, then the existence of such a classical solution $u \in \mathcal{C}^{1+\frac{\eta}{2}, 2+\eta}(\bar{Q})$ ($\eta \in (0, 1)$) can be established. More precisely, by considering a parameterized HJB equation, applying the Leray--Schauder theorem, and using parabolic Schauder estimates, one obtains the desired result. See the arguments in \cite[Theorem 1 \& Proposition 1]{B21} for details.
\end{note}

\begin{rem}
\label{rem:improved_idea}
For large $T$, the constant $R_0$ may become very large. This makes it harder for the monotonicity conditions to be satisfied. One possible way to address this issue is to compute a numerical solution $U^{\lambda}$ on a coarse mesh in advance, use it to estimate the Lipschitz constant $R$, and then replace $R_0$ by $R$ in the computation. In Section \ref{subsec:experiment2}, we implement this idea and observe that it leads to improvements in computational cost.
\end{rem}


To state the convergence theorem for viscosity solutions, we introduce the following notation for the discretization parameters, viewing them as sequences indexed by $k = 1, 2, 3, \dots$:
\begin{gather}
N_t = N_t(k), \quad N_x = N_x(k), \quad \Delta t_k = \frac{T}{N_t(k)}, \quad \Delta x_k = \frac{1}{N_x(k)}.
\end{gather}
Here $\Delta t_k, \Delta x_k\to 0$. We write $\mathcal{H}_k$ for the numerical Hamiltonian on the $k$-th mesh. The stencil $(\bsym{l},\bsym{m})$ is fixed, and we take the constants in (H1) independent of $k$, so that the bound $R_0$ in \eqref{eq:K0_def} is common to all meshes.

\begin{theorem}
\label{main_thm3}
Assume that \eqref{HJB_eq} has a viscosity solution $u \in \mathcal{C}(\bar{Q})$. Fix $\lambda \in (0, 1)$ and assume that $G_{\lambda}$ is monotone on $X_{R_0+1}$ on each mesh. Suppose that the meshes and the choice of Lipschitz constants in (H2) satisfy
\begin{equation}
\label{eq:viscosity_mesh_conditions}
\frac{(\Delta x_k)^2}{\Delta t_k} \to 0, \qquad L_{\mathcal{H}_k}^p(R)\Delta x_k \to 0 \quad \text{for every fixed $R>0$}
\end{equation}
as $k\to\infty$. We introduce the following extension of the grid function $U^\lambda$ to $\bar{Q}$:
$$
u^{\lambda}_k(t, x) := \mathcal{I}\left[U^{\lambda}_{\lfloor\frac{t}{\Delta t_k}\rfloor, \cdot}\right](x) \qquad (t, x) \in \bar{Q}, 
$$
where $\lfloor \cdot \rfloor$ denotes the floor function. At $t=0$ and $t=T$, the time index is $0$ and $N_t(k)$, respectively. Then, $u^{\lambda}_k$ converges uniformly to $u$ on $\bar{Q}$.
\end{theorem}

We will prove Theorem \ref{main_thm3} in Section \ref{sec:proof_main_thm2}.

\begin{rem}
Theorem \ref{main_thm3} requires monotonicity on the larger class $X_{R_0+1}$. The additional margin allows the discrete slopes of the test functions near their contact points to lie in the range where monotonicity can be applied.

If $\mathcal{H}$ is independent of the mesh, (H2) gives the second limit in \eqref{eq:viscosity_mesh_conditions}. For the LF-type numerical Hamiltonian of Example \ref{example:lf_hamiltonian} with $\theta$ chosen as in Example \ref{example:num_Hamilonian1}, one may take
$$
L_{\mathcal{H}_k}^p(R)\Delta x_k = L_H^p(R)\Delta x_k + (1-\lambda)\frac{(\Delta x_k)^2}{\Delta t_k}.
$$
Thus the first limit in \eqref{eq:viscosity_mesh_conditions} implies the second for every fixed $R>0$.
\end{rem}

\begin{note}
In \cite{CL84}, an error estimate of order $\mathcal{O}\left((\Delta t + \Delta x)^{1/2}\right)$ is established for viscosity solutions to HJ equations. However, although our proposed scheme can be regarded as an extension of theirs, we cannot rely on their argument. We emphasize that this is not due to the construction of the scheme; rather, the essential difficulty lies in the appearance of the second-order derivatives.
\end{note}

\section{Proofs of Theorems \ref{main_thm1}, \ref{main_thm4} and \ref{main_thm2}}
\label{sec:proof_main_thm1}

Although this is out of order, we first prove Theorem \ref{main_thm4} since its proof does not rely on any properties of $G_{\lambda}$. In the proof, we identify functions on $\T^d$ with their canonical periodic extensions to $\R^d$.

\begin{proof}[Proof of Theorem \ref{main_thm4}]

Let $K$ satisfy
\begin{equation}
\label{eq:definition_Ks}
\begin{dcases}
K'(s) = L_{\mathcal{H}}^x K(s) + C_{\mathcal{H}}^x & (s \in (0, T]), \\
K(0) = L_{u_T}.
\end{dcases}
\end{equation}
Then, it suffices to show that
$$
|u(t, x) - u(t, y)| \le K(T-t) |x-y|
$$
for any $(t, x, y) \in [0, T] \times \R^d \times \R^d$, since an elementary argument using Gronwall's inequality yields $K(s) \le R_0$. By interchanging the roles of $x$ and $y$, it suffices to prove that
$$
u(t, x) - u(t, y) \le K(T-t) |x-y|
$$
for $(t, x, y) \in (0, T] \times \R^d \times \R^d$. The estimate at $t=0$ then follows from the continuity of $K$ and $u$.

To this end, let $\eps > 0$ be arbitrary and introduce the functions
$$
w(t, x, y) := u_1(t, x) + u_2(t, y) - \vhi(t, x, y), \qquad \vhi(t, x, y) := K(T-t) |x-y| + \frac{\eps}{t}, 
$$
where $u_1 = u$ and $u_2 = -u$. Note that $u_2$ is a viscosity solution of
\begin{equation}
\label{eq:v2_HJB}
\begin{dcases}
- \del_t u - \nu \tr{D^2 u} - H(t, x, -\nabla u) = 0 & \text{in } Q, \\
u(T, \cdot) = -u_T & \text{in } \T^d.
\end{dcases}
\end{equation}

We then consider the maximum value of $w$. If the maximum value of $w$ is attained at some $(T, \bar{x}, \bar{y})$ ($\bar{x}, \bar{y} \in \R^d$), then, since
$$
w(T, \bar{x}, \bar{y}) = u_T(\bar{x}) - u_T(\bar{y}) - \underbrace{K(0)}_{=L_{u_T}} |\bar{x}-\bar{y}| - \frac{\eps}{T} \le 0, 
$$
we have
$$
u(t, x) - u(t, y) \le K(T-t) |x-y| + \frac{\eps}{t}
$$
for any $(t, x, y) \in (0, T] \times \R^d \times \R^d$. Thus, in this case, letting $\eps \to +0$ proves the assertion.

We next consider the case where the maximum is attained at $t < T$. Since $w \to -\infty$ as $t \to 0+$, the maximizer of $w$ lies in $(0, T) \times \R^d \times \R^d$. Suppose that the maximum value of $w$ is strictly positive:
\begin{equation}
\label{ineq:maxw_contradiction}
w(\bar{t}, \bar{x}, \bar{y}) = \max_{(t, x, y) \in (0, T) \times \R^d \times \R^d} w(t, x, y) > 0.
\end{equation}
Then, $\bar{x} \neq \bar{y}$ since $w(t, x, x) = -\eps/t < 0$. Thus, we can take neighborhoods $\bar{x} \in U_x \subset \R^d$ and $\bar{y} \in U_y \subset \R^d$ such that $U_x \cap U_y = \emptyset$. Note that $\vhi$ is of class $\mathcal{C}^{\infty}((0, T) \times U_x \times U_y)$.

We now apply Ishii's lemma \cite[Theorem 8.3]{CIL92} to $w$, with $t$ replaced by $T-t$. It implies the existence of $(\alpha, p, X), (\beta, q, Y) \in \R \times \R^d \times \R^{d\times d}$ satisfying the following properties:
\begin{itemize}
\item[(i)]
\begin{equation}
\label{ineq:propi}
\begin{dcases}
-\alpha - \nu \tr{X} + H(\bar{t}, \bar{x}, p) \le 0, \\
-\beta - \nu \tr{Y} - H(\bar{t}, \bar{y}, -q) \le 0.
\end{dcases}
\end{equation}
\item[(ii)] $p = \nabla_x \vhi(\bar{t}, \bar{x}, \bar{y})$ and $q = \nabla_y \vhi(\bar{t}, \bar{x}, \bar{y})$.
\item[(iii)] $\alpha + \beta = \partial_t \vhi(\bar{t}, \bar{x}, \bar{y})$.
\item[(iv)] For the Hessian matrix of $\vhi$ with respect to $(x, y)$ $A = D^2_{(x, y)} \vhi(\bar{t}, \bar{x}, \bar{y}) \in \R^{2d \times 2d}$, 
$$
\begin{pmatrix} X & O\\ O & Y \end{pmatrix} \le A + \eps A^2, 
$$
Here, $A \le B$ means that $B-A$ is positive semi-definite.
\end{itemize}
Using these properties, we derive a contradiction.

First, we note that
\begin{equation}
\label{eq:iiandiii}
p = -q, \quad |p| = |q| = K(T-\bar{t}), \quad \text{and} \quad \alpha + \beta = -K'(T-\bar{t}) |\bar{x}-\bar{y}| - \frac{\eps}{\bar{t}^2}.
\end{equation}
These equalities follow immediately from the definition of $\vhi$.

Next, from (iv), we can deduce $\tr{(X+Y)} \le 0$. Indeed, setting
$$
Z := \frac{1}{|\bar{x}-\bar{y}|} (I_d - \underbrace{z \otimes z}_{\mathclap{=(z_i z_j)_{1 \le i, j\le d}}}) \in \R^{d \times d} \qquad \text{and} \qquad z := \frac{1}{|\bar{x}-\bar{y}|} (\bar{x}-\bar{y}) \in \R^d, 
$$
a direct calculation gives $$
D^2_{xx} \vhi(\bar{t}, \bar{x}, \bar{y}) = D^2_{yy} \vhi(\bar{t}, \bar{x}, \bar{y}) = K(T-\bar{t}) Z, \qquad D^2_{xy} \vhi(\bar{t}, \bar{x}, \bar{y}) = D^2_{yx} \vhi(\bar{t}, \bar{x}, \bar{y}) = -K(T-\bar{t}) Z.
$$
Hence, $A = K(T-\bar{t}) \begin{pmatrix} Z & -Z\\ -Z & Z \end{pmatrix}$. Moreover, since $|z|=1$, we have
$$
\left((z\otimes z)^2\right)_{ij} = \sum_{k=1}^d (z_iz_k) (z_kz_j) = z_iz_j \sum_{k=1}^d z_k^2 = z_i z_j, 
$$
which implies $(z \otimes z)^2 = z\otimes z$. From this, we also have
$$
Z^2 = \frac{1}{|\bar{x}-\bar{y}|^2} \left[I_d^2 - 2 (z \otimes z) + (z \otimes z)^2\right] = \frac{1}{|\bar{x}-\bar{y}|^2} (I_d - z \otimes z) = \frac{1}{|\bar{x}-\bar{y}|}Z.
$$
Hence, 
$$
A^2 = K(T-\bar{t})^2\begin{pmatrix} 2Z^2 & -2Z^2\\ -2Z^2 & 2Z^2 \end{pmatrix}
= \frac{2K(T-\bar{t})}{|\bar{x}-\bar{y}|} A.
$$
Thus, for any $k=1, 2, \dots, d$, 
$$
\begin{pmatrix} e_k \\ e_k \end{pmatrix}^{\sf{T}}
\begin{pmatrix}X & O\\ O & Y\end{pmatrix}
\begin{pmatrix} e_k \\ e_k \end{pmatrix}
\le K(T-\bar{t})\left[1 + \frac{2\eps K(T-\bar{t})}{|\bar{x}-\bar{y}|}\right]
\begin{pmatrix} e_k \\ e_k \end{pmatrix}^{\sf{T}}
\begin{pmatrix}Z & -Z\\ -Z & Z\end{pmatrix}
\begin{pmatrix} e_k \\ e_k \end{pmatrix} = 0, 
$$
from which we obtain $X_{kk} + Y_{kk} \le 0$ for all $k$. This implies $\tr{(X+Y)} \le 0$.

Adding the two inequalities in \eqref{ineq:propi}, we have
$$
-(\alpha + \beta) - \nu \tr{(X+Y)} \le - [H(\bar{t}, \bar{x}, p) - H(\bar{t}, \bar{y}, -q)].
$$
Here, we observe that
$$
|H(t, x, p) - H(t, y, p)| \le (L_{\mathcal{H}}^x |p|+C_{\mathcal{H}}^x) |x-y|.
$$
Indeed, this estimate follows by taking $\bsym{a}_k=(p_k,\dots,p_k)$ in (H1), observing that $\|\bsym{a}\|=\max_k|p_k|\le |p|$, and using the consistency of $\mathcal{H}$.

Using \eqref{eq:iiandiii} and that $\tr{(X+Y)} \le 0$, we further deduce
\begin{align*}
K'(T-\bar{t})|\bar{x} - \bar{y}| + \frac{\eps}{\bar{t}^2} &\le - [H(\bar{t}, \bar{x}, p) - H(\bar{t}, \bar{y}, p)]\\
&\le (L_{\mathcal{H}}^x |p|+C_{\mathcal{H}}^x) |\bar{x} - \bar{y}|\\
&= [L_{\mathcal{H}}^x K(T-\bar{t}) + C_{\mathcal{H}}^x]|\bar{x} - \bar{y}|\\
&= K'(T-\bar{t}) |\bar{x} - \bar{y}|, 
\end{align*}
where we have used the definition of $K$ in \eqref{eq:definition_Ks} in the last line. Therefore, we arrive at $\eps/\bar{t}^2 \le 0$, which is a contradiction.

Consequently, we have $w(t, x, y) \le 0$ for any $(t, x, y) \in (0, T] \times \R^d \times \R^d$. Letting $\eps \to +0$, we obtain
$$
u(t, x) - u(t, y) \le K(T-t) |x-y|.
$$
This completes the proof.
\end{proof}

We next turn to the proofs of Theorems \ref{main_thm1} and \ref{main_thm2}. Both here and in Section \ref{sec:proof_main_thm2}, we restrict our attention to the one-dimensional case for notational simplicity. The arguments, however, extend readily to higher dimensions. We first prove some basic properties of the operator $G_\lambda$ that will be used in the following argument.

We introduce the shift operator: let $\sigma_1 : \mathcal{B}(\mathcal{G}_{\Delta x}) \to \mathcal{B}(\mathcal{G}_{\Delta x})$ be such that $\sigma_1 \phi = \phi_{\cdot + 1}$ for $\phi \in \mathcal{B}(\mathcal{G}_{\Delta x})$.

\begin{lemma}
\label{lem:properties_of_G_lambda}
Let $\lambda \in (0, 1)$. Given $R \ge 0$, we assume that $G_{\lambda}$ is monotone on $X_R$. Then, for any $\phi, \psi \in X_R$, the following properties hold:
\begin{itemize}
\item[(i)] For all $(n, i) \in \Lambda_t \times \Lambda_x$ and constant $c \in \R$, one has
$$
G_{\lambda}^1(\phi+c, n, i) = G_{\lambda}^1(\phi, n, i) + (1-\lambda) c.
$$
Thus, $G_{\lambda}$ commutes with the addition of constants:
$$
G_{\lambda}(\phi+c, n, i) = G_{\lambda}(\phi, n, i) + c.
$$
\item[(ii)] (Nonexpansiveness) One has
$$
\|G_{\lambda}(\phi, \cdot, \cdot)-G_{\lambda}(\psi, \cdot, \cdot)\|_\infty \le \|\phi-\psi\|_\infty, 
$$
where $\|\phi-\psi\|_\infty:=\max_i|\phi_i-\psi_i|$.
\item[(iii)] For all $(n, i) \in \Lambda_t \times \Lambda_x$, one has
$$
|G_{\lambda}^1(\phi, n, i+1) - G_{\lambda}^1(\sigma_1 \phi, n, i)| \le \left(L_{\mathcal{H}}^xR+C_{\mathcal{H}}^x\right)\Delta t \Delta x.
$$
\end{itemize}
\end{lemma}

\begin{rem}
Before proceeding to the proof, we remark the following two points. First, if $\phi \in X_R$, then $\phi + c \in X_R$ for any constant $c \in \R$. This fact will be used throughout the following argument without mention. Second, the proof of (iii) does not require the monotonicity of $G_{\lambda}$. This follows solely from the spatial Lipschitz bound for $\mathcal{H}$.
\end{rem}

\begin{proof}
\begin{itemize}
\item[(i)] This is obtained by a direct computation.
\item[(ii)] Since $\psi - \|\phi-\psi\|_{\infty} \le \phi \le \psi + \|\phi-\psi\|_{\infty}$, by the monotonicity of $G_{\lambda}$ on $X_R$, we have
$$
G_{\lambda}(\psi - \|\phi-\psi\|_{\infty}, n, i) \le G_{\lambda}(\phi, n, i) \le G_{\lambda}(\psi + \|\phi-\psi\|_{\infty}, n, i).
$$
Applying (i) to both bounds and taking the maximum over $(n,i)$ gives (ii).
\item[(iii)] By the spatial Lipschitz bound \eqref{assum:numH_Lipx} for $\mathcal{H}$, we have
\begin{align*}
|G_{\lambda}^1(\phi, n, i+1) - G_{\lambda}^1(\sigma_1 \phi, n, i)|&= \Delta t\left|\mathcal{H}\left(t_n, x_{i+1}, \frac{\phi_{i-l+2}-\phi_{i-l+1}}{\Delta x}, \dots, \frac{\phi_{i+m+2}-\phi_{i+m+1}}{\Delta x}\right)\right.\\
&\qquad \left.- \mathcal{H}\left(t_n, x_i, \frac{\phi_{i-l+2}-\phi_{i-l+1}}{\Delta x}, \dots, \frac{\phi_{i+m+2}-\phi_{i+m+1}}{\Delta x}\right)\right|\\
&\le \left(L_{\mathcal{H}}^xR+C_{\mathcal{H}}^x\right) \Delta t \Delta x.
\end{align*}
\end{itemize}
\end{proof}

\begin{lemma}
Let $\phi\in\mathcal{C}^2(\T)$ and $R\ge \|\phi'\|_{L^\infty(\T)}$. Then, for any $(n, i)\in\Lambda_t\times\Lambda_x$, 
\begin{equation}
\label{numHamiltonian_error}
\left|\mathcal H(t_n, x_i, \mathcal D\phi_i)-H(t_n, x_i, \phi'(x_i))\right|
\le C L_{\mathcal H}^p(R)\|\phi''\|_{L^\infty(\T)}\Delta x.
\end{equation}
The constant $C>0$ depends only on the stencil.
\end{lemma}

\begin{proof}
First, we note that for $j = i-l, i-l+1, \dots, i+m$, 
\begin{align*}
\left|\frac{\phi(x_{j+1})-\phi(x_j)}{\Delta x} - \phi'(x_i)\right| &\le \|\phi''\|_{L^{\infty}(\T)} (|i-j|+1) \Delta x \le \|\phi''\|_{L^{\infty}(\T)} \left(\max\{l, m\}+1\right) \Delta x.
\end{align*}
Thus, by the consistency of $\mathcal{H}$ and the Lipschitz property \eqref{assum:numH_Lipp}, we have
\begin{align*}
&\left|\mathcal{H}\left(t_n, x_i, \frac{\phi(x_{i-l+1})-\phi(x_{i-l})}{\Delta x}, \dots, \frac{\phi(x_{i+m+1})-\phi(x_{i+m})}{\Delta x}\right) - H(t_n, x_i, \phi'(x_i))\right|\\
&= \left|\mathcal{H}\left(t_n, x_i, \frac{\phi(x_{i-l+1})-\phi(x_{i-l})}{\Delta x}, \dots, \frac{\phi(x_{i+m+1})-\phi(x_{i+m})}{\Delta x}\right) - \mathcal{H}\left(t_n, x_i, \phi'(x_i), \dots, \phi'(x_i)\right)\right|\\
&\le L_{\mathcal{H}}^p(R) \sqrt{l+m+1}\left(\max\{l,m\}+1\right)\|\phi''\|_{L^\infty(\T)}\Delta x.
\end{align*}
This proves \eqref{numHamiltonian_error} with $C=\sqrt{l+m+1}\left(\max\{l,m\}+1\right)$.
\end{proof}

\begin{lemma}[Consistency of $G_{\lambda}$]
\label{lem:consistency}
Let $\phi\in\mathcal{C}^{1+\frac{\eta}{2}, 2+\eta}(\bar{Q})$ for some $\eta\in(0, 1]\cup\{2\}$ and take $R\ge\|\del_x\phi\|_{L^\infty(Q)}$. Set
\begin{equation}
\label{def:HJB_op}
F(\phi, t, x) := -\del_t \phi(t, x) - \nu \del_x^2 \phi(t, x) + H(t, x, \del_x \phi(t, x)).
\end{equation}
Then, for $n=1,\dots,N_t$ and $i\in\Lambda_x$, we have
\begin{align}
\left|\frac{\phi(t_{n-1}, x_i)-G_\lambda(\phi(t_n, x_\cdot), n, i)}{\Delta t}
-F(\phi, t_n, x_i)\right|\le C\left\{\frac{(\Delta x)^2}{\Delta t}+L_{\mathcal H}^p(R)\Delta x
+\left[1+\nu\left(\frac{\nu}{\lambda}\right)^{\frac{\eta}{2}}\right](\Delta t)^{\frac{\eta}{2}}\right\}, 
\label{ineq:consistency}
\end{align}
where $C$ depends only on $\eta$, $\|\phi\|_{\mathcal C^{1+\frac{\eta}{2}, 2+\eta}(\bar{Q})}$, and the stencil.
\end{lemma}

\begin{proof}
First, we observe
\begin{align}
\label{ineq:consitency_inequality0}
&\left|\frac{\phi(t_{n-1}, x_i) - G_{\lambda}(\phi(t_n, x_{\cdot}), n, i)}{\Delta t} - F(\phi, t_n, x_i)\right|\notag\\
&\le \underbrace{\left|\frac{\phi(t_n, x_i) - \phi(t_{n-1}, x_i)}{\Delta t} - \del_t \phi(t_n, x_i)\right|}_{ = (\mathrm{a})}\notag\\
& \qquad + \left|\frac{\lambda}{\Delta t} \left[\frac{1}{2} \sum_{s = \pm1} \mathcal{I}[\phi(t_n,\cdot)]\left(x_i + s \sqrt{\frac{2 \nu \Delta t}{\lambda}}\right) - \phi(t_n, x_i)\right] - \nu \del_x^2 \phi(t_n, x_i)\right| \notag\\
&\qquad + \left|\mathcal H\left(t_n, x_i, \mathcal D[\phi(t_n, \cdot)]_i\right)-H(t_n, x_i, \del_x\phi(t_n, x_i))\right|\notag\\
&\le (\mathrm{a}) + \underbrace{\left|\frac{\lambda}{\Delta t} \left[\frac{1}{2} \sum_{s = \pm1} \phi\left(t_n, x_i + s \sqrt{\frac{2 \nu \Delta t}{\lambda}}\right) - \phi(t_n, x_i)\right] - \nu \del_x^2 \phi(t_n, x_i)\right|}_{ = (\mathrm{b})} \notag\\
&\qquad + C\|\del_x^2\phi\|_{L^\infty(Q)}
\left[\frac{(\Delta x)^2}{\Delta t}+L_{\mathcal H}^p(R)\Delta x\right], 
\end{align}
where we used the interpolation error estimate (Lemma \ref{lem:interp_error}) and \eqref{numHamiltonian_error}.

The term $(\mathrm{a})$ can be estimated as follows:
\begin{align*}
(\mathrm{a}) &= \left|\del_t\phi(\tau_n, x_i)-\del_t\phi(t_n, x_i)\right| \le C |\tau_n-t_n|^{\frac{\eta}{2}} \le C(\Delta t)^{\frac{\eta}{2}}.
\end{align*}
Here, $\tau_n\in(t_{n-1}, t_n)$ is obtained from the mean value theorem, and we have used the uniform $\eta/2$-H\"{o}lder bound for $\del_t\phi$ in time (the Lipschitz bound for $\eta=2$).

In order to estimate $(\mathrm{b})$, we separate the proof into two cases: (i) $\eta \in (0, 1]$ and (ii) $\eta = 2$.

\noindent (i) (Case: $\eta \in (0, 1]$) By Taylor's theorem, for $s = \pm 1$, we have
\begin{multline*}
\phi\left(t_n, x_i+s\sqrt{\frac{2 \nu \Delta t}{\lambda}}\right) = \phi(t_n, x_i) + s \sqrt{\frac{2 \nu \Delta t}{\lambda}} \del_x \phi(t_n, x_i)\\
+\frac{2 \nu \Delta t}{\lambda} \int_0^1 \del_x^2 \phi\left(t_n, x_i+s\theta \sqrt{\frac{2 \nu \Delta t}{\lambda}}\right)(1-\theta)\, d\theta.
\end{multline*}
Taking the average over $s = \pm1$, the first-order terms cancel, and therefore
\begin{equation*}
(\mathrm{b}) = \nu \left|\sum_{s = \pm1} \int_0^1 \left[\del_x^2 \phi\left(t_n, x_i+s\theta\sqrt{\frac{2 \nu \Delta t}{\lambda}}\right) - \del_x^2 \phi(t_n, x_i)\right](1-\theta)\, d\theta\right|.
\end{equation*}
By the $\eta$-H\"{o}lder continuity of $\del_x^2 \phi$ in $x$, we deduce that
\begin{equation*}
|(\mathrm{b})|
\le \frac{2\nu}{(1+\eta)(2+\eta)} \|\del_x^2 \phi\|_{\mathcal{C}^{\frac{\eta}{2}, \eta}(\bar{Q})} \left(\frac{2 \nu \Delta t}{\lambda}\right)^{\frac{\eta}{2}} \le C \nu \left(\frac{\nu}{\lambda}\right)^{\frac{\eta}{2}} (\Delta t)^{\frac{\eta}{2}}, 
\end{equation*}
where the constant $C$ depends only on $\eta$ and $\|\del_x^2 \phi\|_{\mathcal{C}^{\frac{\eta}{2}, \eta}(\bar{Q})}$. Combining the estimates for $(\mathrm{a})$ and $(\mathrm{b})$ with \eqref{ineq:consitency_inequality0}, we obtain \eqref{ineq:consistency} for $\eta \in (0, 1]$.

\noindent (ii) (Case: $\eta = 2$) In this case, one can use Taylor's theorem up to second order with a third-order remainder term:
\begin{multline*}
\phi\left(t_n, x_i + s \sqrt{\frac{2 \nu \Delta t}{\lambda}}\right) = \phi(t_n, x_i) + s \sqrt{\frac{2 \nu \Delta t}{\lambda}} \del_x \phi(t_n, x_i) + \frac{\nu \Delta t}{\lambda} \del_x^2 \phi(t_n, x_i)\\
+ \frac{s}{2} \left(\sqrt{\frac{2 \nu \Delta t}{\lambda}}\right)^3 \int_0^1 \del_x^3 \phi\left(t_n, x_i + s \theta \sqrt{\frac{2 \nu \Delta t}{\lambda}}\right)(1-\theta)^2\, d\theta.
\end{multline*}
As before, taking the average over $s = \pm1$, the first-order terms cancel, and therefore
\begin{equation*}
(\mathrm{b}) = \frac{\nu}{2} \sqrt{\frac{2 \nu \Delta t}{\lambda}} \left|\sum_{s = \pm1} s \int_0^1 \del_x^3 \phi\left(t_n, x_i + s \theta\sqrt{\frac{2 \nu \Delta t}{\lambda}}\right) (1-\theta)^2\, d\theta\right|.
\end{equation*}
By the Lipschitz continuity of $\del_x^3 \phi$ in $x$, we deduce that
\begin{equation*}
|(\mathrm{b})| \le \frac{\nu^2 \Delta t}{6 \lambda} \sup_{t\in[0,T]}\operatorname{Lip}\left(\del_x^3\phi(t,\cdot)\right) \le C \frac{\nu^2}{\lambda} \Delta t,
\end{equation*}
where the constant $C$ depends only on $\eta$ and the uniform spatial Lipschitz bound for $\del_x^3\phi$. Together with \eqref{ineq:consitency_inequality0}, the estimates for $(\mathrm{a})$ and $(\mathrm{b})$ yield the desired bound \eqref{ineq:consistency} for $\eta = 2$.
\end{proof}

Having established the properties of the scheme required for the argument, we now proceed to the proofs of Theorems \ref{main_thm1} and \ref{main_thm2}.

\begin{proof}[Proof of Theorem \ref{main_thm1}]
\begin{itemize}
\item[(i)] The proof proceeds by proving the inequality
\begin{equation}
\label{ineq:Lip_estimate_Ulambda}
\left|\frac{U^{\lambda}_{n, i+1} - U^{\lambda}_{n, i}}{\Delta x}\right| \le L_n := \left(1+L_{\mathcal{H}}^x \Delta t\right)^{N_t-n} L_{u_T} + C_{\mathcal{H}}^x \Delta t \sum_{k = 0}^{N_t-n-1} \left(1+L_{\mathcal{H}}^x \Delta t\right)^k
\end{equation}
via backward mathematical induction. Note that since $L_n \le R_0$, we can apply the monotonicity of $G_{\lambda}$ to $U^{\lambda}_{n, \cdot}$ at each step $n$.

The terminal condition gives \eqref{ineq:Lip_estimate_Ulambda} at $n=N_t$. Suppose the bound holds at step $n$ and set $\phi=U^\lambda_{n, \cdot}$. On the uniform periodic grid, $\mathcal I[\sigma_1\phi](x)=\mathcal I[\phi](x+\Delta x)$, so $G_\lambda^2(\phi, n, i+1)=G_\lambda^2(\sigma_1\phi, n, i)$. Lemma \ref{lem:properties_of_G_lambda} (iii) with $R=L_n$ thus bounds the difference between $G_\lambda(\phi, n, i+1)$ and $G_\lambda(\sigma_1\phi, n, i)$. Since $\phi$ and $\sigma_1\phi$ lie in $X_{R_0}$, part (ii) of the lemma bounds the difference between $G_\lambda(\sigma_1\phi, n, i)$ and $G_\lambda(\phi, n, i)$. Combining the two bounds gives
\begin{align*}
\left|\frac{U^\lambda_{n-1, i+1}-U^\lambda_{n-1, i}}{\Delta x}\right| &\le \frac{\|\sigma_1\phi-\phi\|_\infty}{\Delta x}+(L_{\mathcal H}^x L_n+C_{\mathcal{H}}^x)\Delta t\\
&\le (1+L_{\mathcal H}^x\Delta t)L_n+C_{\mathcal{H}}^x\Delta t
 = L_{n-1}.
\end{align*}
Therefore, inequality \eqref{ineq:Lip_estimate_Ulambda} also holds for $n-1$. This completes the induction step, and hence \eqref{ineq:Lip_estimate_Ulambda} holds for all $n = 0, 1, \dots, N_t$. 

Now, if $L_{\mathcal{H}}^x>0$, the formula for a geometric sum gives
\begin{align*}
L_n &= \left(1+L_{\mathcal{H}}^x \Delta t\right)^{N_t-n} L_{u_T}+C_{\mathcal{H}}^x\Delta t\cdot\frac{\left(1+L_{\mathcal{H}}^x \Delta t\right)^{N_t-n}-1}{L_{\mathcal{H}}^x\Delta t}\\
&\le \left(1+L_{\mathcal{H}}^x \Delta t\right)^{N_t}L_{u_T}+\frac{C_{\mathcal{H}}^x}{L_{\mathcal{H}}^x}\left[\left(1+L_{\mathcal{H}}^x \Delta t\right)^{N_t}-1\right]\\
&\le e^{T L_{\mathcal{H}}^x}L_{u_T}+\frac{C_{\mathcal{H}}^x}{L_{\mathcal{H}}^x}\left(e^{T L_{\mathcal{H}}^x}-1\right) = R_0,
\end{align*}
where we have used $N_t\Delta t = T$ and $(1+L_{\mathcal{H}}^x\Delta t)^{N_t} \le e^{T L_{\mathcal{H}}^x}$.

On the other hand, if $L_{\mathcal{H}}^x = 0$, then
$$
L_n = L_{u_T}+(N_t-n)\Delta t C_{\mathcal{H}}^x \le L_{u_T}+T C_{\mathcal{H}}^x = R_0.
$$
Combining these estimates with \eqref{ineq:Lip_estimate_Ulambda} concludes the proof.
\item[(ii)] We introduce the constant function $\bsym{1}\in\mathcal{B}(\mathcal{G}_{\Delta x})$ with $\bsym{1}_i=1$ for every $i\in\Lambda_x$. Letting
$$
K_n := \|u_T\|_{L^{\infty}(\T)} + (T-t_n) \|H(\cdot, \cdot, 0)\|_{L^{\infty}(Q)}, 
$$
we prove $|U^{\lambda}_{n, i}| \le K_n$ by mathematical induction. The case $n = N_t$ obviously holds.

Assuming it holds for $n$, we consider the case $n-1$. From the result in (i), we have $U^{\lambda}_{n, \cdot}, K_n \bsym{1} \in X_{R_0}$. Thus, since $U^{\lambda}_{n, \cdot} \le K_n \bsym{1}$, we can use the monotonicity of $G_{\lambda}$:
$$
U_{n-1, i}^{\lambda} = G_{\lambda}(U^{\lambda}_{n, \cdot}, n, i) \le G_{\lambda}(K_n\bsym{1}, n, i) = K_n - \Delta t H(t_n, x_i, 0) \le K_{n-1}.
$$
Similarly, we see that $U_{n-1, i}^{\lambda} \ge -K_{n-1}$, which gives $|U^{\lambda}_{n-1, i}|\le K_{n-1}\le M_0$.
\end{itemize}
\end{proof}

\begin{proof}[Proof of Theorem \ref{main_thm2}]
\emph{(1)} By Theorems \ref{main_thm1} and \ref{main_thm4}, the grid functions $U^\lambda_{n, \cdot}$ and $u(t_n, x_\cdot)$ lie in $X_{R_0}$ for each $n$. Put $E_n:=\max_i |U^\lambda_{n, i}-u(t_n, x_i)|$. Applying the nonexpansiveness of $G_\lambda$ and using \eqref{prop_scheme} gives
$$
E_{n-1}\le E_n + \max_i\left|G_\lambda\left(u(t_n, x_\cdot), n, i\right)-u(t_{n-1}, x_i)\right|.
$$
By continuity up to $t=T$, $F(u, t_n, x_i)=0$ also holds at the last time level. Since $\|\del_x u\|_{L^\infty(Q)}\le R_0$ by Theorem \ref{main_thm4}, Lemma \ref{lem:consistency} with $R=R_0$ bounds the second term by $\Delta t$ times the right-hand side of \eqref{ineq:consistency} with $\phi=u$. Summing from $E_{N_t}=0$ and using $N_t\Delta t=T$ gives (1).

\emph{(2)} For the LF-type numerical Hamiltonian of Example \ref{example:lf_hamiltonian}, \eqref{ineq:monotone_cond1} is the monotonicity condition \eqref{ineq:monotone_cond} with $R=R_0$. The estimate therefore follows from (1).
\end{proof}

\section{Proof of Theorem \ref{main_thm3}}
\label{sec:proof_main_thm2}

\begin{lemma}
\label{lem:proof_main_thm3}
For a given $(t, x)\in\bar{Q}$, let $(n(k), i(k))\in(\Lambda_t\setminus\{0\})\times\Lambda_x$ be such that $(t_{n(k)}, x_{i(k)})\to(t, x)$. Under the mesh and numerical Hamiltonian assumptions of Theorem \ref{main_thm3}, for any $\phi\in\mathcal C^\infty(\bar{Q})$ we have
\begin{equation*}
\lim_{k \to \infty} \frac{\phi(t_{n(k)-1}, x_{i(k)}) - G_{\lambda}(\phi(t_{n(k)}, x_{\cdot}), n(k), i(k))}{\Delta t_k} = F(\phi, t, x), 
\end{equation*}
where $F$ is defined by \eqref{def:HJB_op}.
\end{lemma}

\begin{proof}
Apply Lemma \ref{lem:consistency} with $\eta=2$ and a fixed $R>\|\del_x\phi\|_{L^\infty(Q)}$. By \eqref{eq:viscosity_mesh_conditions}, both the interpolation term and the numerical Hamiltonian term in \eqref{ineq:consistency} tend to zero. Since $\Delta t_k\to0$, we obtain
\begin{align*}
\lim_{k \to \infty} \frac{\phi(t_{n(k)-1}, x_{i(k)}) - G_{\lambda}(\phi(t_{n(k)}, x_{\cdot}), n(k), i(k))}{\Delta t_k} &= \lim_{k \to \infty} F(\phi, t_{n(k)}, x_{i(k)}) = F(\phi, t, x), 
\end{align*}
where the last equality follows from the continuity of $F(\phi, \cdot, \cdot)$.
\end{proof}

We will use monotonicity at a single grid point $x_{i_0}$. On a sufficiently fine grid, let $J$ be a consecutive set of nodes in a periodic interval of length less than $1/2$, containing the nodes used by $\mathcal{H}$ and by the interpolation in $G_\lambda^2$ at $x_{i_0}$. Suppose that $\phi_j\le\psi_j$ for $j\in J$ and that
\begin{equation}
\label{ineq:remark_monotonicity}
\left|\frac{\phi_{j+1}-\phi_j}{\Delta x}\right|,\ \left|\frac{\psi_{j+1}-\psi_j}{\Delta x}\right|\le R \qquad (j,j+1\in J).
\end{equation}
Extend each grid function from the two endpoints of $J$ by linear interpolation along the complementary arc. The extensions remain ordered and belong to $X_R$, since the complementary arc is longer than $J$. Their values on $J$ determine the update at $x_{i_0}$. Monotonicity on $X_R$ therefore gives $G_\lambda(\phi,n,i_0)\le G_\lambda(\psi,n,i_0)$. In higher dimensions one can use a grid box and perform the same extension in each coordinate direction.

\begin{proof}[Proof of Theorem \ref{main_thm3}]

Although the proof is based on a standard argument appearing, for example, in \cite{BC97, BS91, CCDS23, CS14}, some modifications are required, and so we provide it here for completeness.

For $(t, x) \in \bar{Q}$, define the upper and lower half-relaxed limits by
\begin{align}
\label{eq:def_viscosity_sub_supersols}
\overline{u}^{\lambda}(t, x) := \limsup_{\substack{(s, y) \to (t, x) \\ k \to \infty}} u^{\lambda}_k(s, y), \qquad 
\underline{u}^{\lambda}(t, x) := \liminf_{\substack{(s, y) \to (t, x) \\ k \to \infty}} u^{\lambda}_k(s, y), 
\end{align}
where $(s, y)$ ranges over $\bar{Q}$. We prove that $\overline{u}^{\lambda}$ and $\underline{u}^{\lambda}$ are a viscosity subsolution and a viscosity supersolution to \eqref{1dHJB_eq}, respectively. Since the argument is essentially the same in both cases, we present the proof only for $\overline{u}^{\lambda}$.

To this end, we take $(\bar{t}, \bar{x}) \in Q$ and $\phi \in \mathcal{C}^{\infty}(\bar{Q})$ such that $\overline{u}^{\lambda} - \phi$ has a strict local maximum $0$ at $(\bar{t}, \bar{x})$. By increasing $\phi$ away from $(\bar{t}, \bar{x})$, we may assume that this is a strict global maximum on $\bar{Q}$. Since $u^{\lambda}_k$ is constant in time on each interval $[t_n, t_{n+1})$, the upper half-relaxed limit in \eqref{eq:def_viscosity_sub_supersols} can be computed using grid times. Thus, after passing to a subsequence, we can choose $\tau_k=t_{\iota(k)}$ and $\xi_k\in\T$ with the following properties (see, for instance, \cite[Chapter V, Lemmas 1.5 and 1.6]{BC97}):
\begin{itemize}
\item[(i)] $(\tau_k, \xi_k) \to (\bar{t}, \bar{x})$;
\item[(ii)] $(\tau_k, \xi_k)$ is a maximizer of $u^{\lambda}_k - \phi$ on $\{t_n : n\in\Lambda_t\}\times\T$;
\item[(iii)] $\lim\limits_{k \to \infty} [u^{\lambda}_k(\tau_k, \xi_k) - \phi(\tau_k, \xi_k)] = \overline{u}^{\lambda}(\bar{t}, \bar{x}) - \phi(\bar{t}, \bar{x})$.
\end{itemize}
Since $\bar{t}<T$, we have $\iota(k)<N_t(k)$ for all sufficiently large $k$. Putting $\delta_k := u^{\lambda}_k(\tau_k, \xi_k) - \phi(\tau_k, \xi_k)$, we have
\begin{equation}
\label{ineq:proof_main_thm1}
U^{\lambda}_{\iota(k)+1, i} = u^{\lambda}_k(t_{\iota(k)+1}, x_i) \le \phi(t_{\iota(k)+1}, x_i) + \delta_k.
\end{equation}
Here, because $(\tau_k, \xi_k)$ is a maximizer of $u^{\lambda}_k - \phi$, we find
$$
\phi(\tau_k, \xi_k) - \phi(\tau_k, x) \le u^{\lambda}_k(\tau_k, \xi_k) - u^{\lambda}_k(\tau_k, x)
$$
for any $x \in \T$. Hence, we obtain
$$
|\del_x \phi(\tau_k, \xi_k)| \le \sup_{x \in \T, x\neq \xi_k} \frac{|u^{\lambda}_k(\tau_k, \xi_k) - u^{\lambda}_k(\tau_k, x)|}{|\xi_k - x|} \le R_0, 
$$
since $u^{\lambda}_k$ is a linear interpolation of $U^{\lambda}$ whose spatial Lipschitz constant is bounded by $R_0$.

Let $i\in\Lambda_x$ satisfy $|x_i-\xi_k|\le\Delta x_k$. The Hamiltonian stencil has fixed width in grid cells, and the diffusion step uses interpolation at $x_i\pm\sqrt{2\nu\Delta t_k/\lambda}$. Thus all nodes used by the update lie in a periodic interval about $\xi_k$ of length $\mathcal{O}(\Delta x_k+\sqrt{\Delta t_k})$. Since $t_{\iota(k)+1}=\tau_k+\Delta t_k$ and $|\del_x\phi(\tau_k,\xi_k)|\le R_0$, continuity of $\del_x\phi$ gives $|\del_x\phi(t_{\iota(k)+1},x)|\le R_0+1$ throughout this interval for all sufficiently large $k$. The mean value theorem gives the same bound for the difference quotients there. Together with Theorem \ref{main_thm1} (i), this verifies \eqref{ineq:remark_monotonicity} for $U^\lambda_{\iota(k)+1,\cdot}$ and $\phi(t_{\iota(k)+1},x_\cdot)+\delta_k$. Using \eqref{ineq:proof_main_thm1} and the local comparison above, we obtain
\begin{align}
U^{\lambda}_{\iota(k), i}
&= G_{\lambda}(U^{\lambda}_{\iota(k)+1, \cdot}, \iota(k)+1, i) \notag\\
&\le G_{\lambda}(\phi(t_{\iota(k)+1}, x_\cdot)+\delta_k, \iota(k)+1, i) \notag \\
&= G_{\lambda}(\phi(t_{\iota(k)+1}, x_\cdot), \iota(k)+1, i) +\delta_k
\label{ineq:proof_main_thm2}
\end{align}
for any $i \in \Lambda_x$ such that $|x_i-\xi_k| \le \Delta x_k$. Now, since $\beta_i(\xi_k) = 0$ for any $i \in \Lambda_x$ such that $|x_i - \xi_k| > \Delta x_k$, multiplying both sides of \eqref{ineq:proof_main_thm2} by $\beta_i(\xi_k)$ and summing over all $i \in \Lambda_x$, we derive
$$
u^{\lambda}_k(\tau_k, \xi_k) \le \sum_{i \in \Lambda_x} G_{\lambda}\left(\phi(t_{\iota(k)+1}, x_\cdot), \iota(k)+1, i\right) \beta_i(\xi_k) + \delta_k.
$$
Therefore, by the definition of $\delta_k$, we arrive at
\begin{equation}
\label{ineq:proof_main_thm3}
\phi(\tau_k, \xi_k) \le \sum_{i \in \Lambda_x} G_{\lambda}\left(\phi(t_{\iota(k)+1}, x_\cdot), \iota(k)+1, i\right) \beta_i(\xi_k).
\end{equation}
Applying the interpolation estimate in Lemma \ref{lem:interp_error} to $\phi(t_{\iota(k)}, \cdot)$ and using \eqref{ineq:proof_main_thm3}, we obtain
\begin{equation}
\label{ineq:proof_main_thm4}
\sum_{i \in \Lambda_x} \beta_i(\xi_k) \left[\phi(t_{\iota(k)}, x_i) - G_{\lambda}\left(\phi(t_{\iota(k)+1}, x_\cdot), \iota(k)+1, i\right)\right] \le C(\Delta x_k)^2.
\end{equation}
Dividing both sides of \eqref{ineq:proof_main_thm4} by $\Delta t_k$ and passing to the limit, we deduce that
\begin{equation}
\label{ineq:proof_main_thm5}
\limsup_{k \to \infty} \sum_{i \in \Lambda_x} \beta_i(\xi_k) \frac{\phi(t_{\iota(k)}, x_i) - G_{\lambda}\left(\phi(t_{\iota(k)+1}, x_\cdot), \iota(k)+1, i\right)}{\Delta t_k} \le 0, 
\end{equation}
where we have used $(\Delta x_k)^2/\Delta t_k \to 0$ ($k \to \infty$).

Since $\xi_k \to \bar{x}$, we have $x_i \to \bar{x}$ ($k \to \infty$) for every $i$ for which $\beta_i(\xi_k)$ appearing in \eqref{ineq:proof_main_thm5} is not $0$. As $t_{\iota(k)+1}=\tau_k+\Delta t_k \to \bar{t}$, Lemma \ref{lem:proof_main_thm3} applies with $n(k)=\iota(k)+1\ge 1$ also when $\bar{t}=0$. We thus obtain
$$
-\del_t \phi(\bar{t}, \bar{x}) - \nu \del_x^2 \phi(\bar{t}, \bar{x}) + H(\bar{t}, \bar{x}, \del_x \phi(\bar{t}, \bar{x})) \le 0.
$$
On the other hand, by proceeding as in the argument of \cite[Lemma 4.2 (i)]{CPS25}, one can derive $\overline{u}^{\lambda}(T, \cdot) = \underline{u}^{\lambda}(T, \cdot) = u_T$ in $\T$. Therefore, $\overline{u}^{\lambda}$ is a viscosity subsolution of \eqref{1dHJB_eq}.

Now, since $\overline{u}^{\lambda}$ and $\underline{u}^{\lambda}$ are, respectively, a viscosity subsolution and a viscosity supersolution, the comparison principle (Assumption \ref{assum:comparison_principle}) implies that $\overline{u}^{\lambda} \le \underline{u}^{\lambda}$ in $Q$. The reverse inequality $\underline{u}^{\lambda} \le \overline{u}^{\lambda}$ follows immediately from their definitions \eqref{eq:def_viscosity_sub_supersols}. Thus, by the uniqueness of the viscosity solution, we conclude that $\overline{u}^{\lambda} = \underline{u}^{\lambda} = u$ on $Q$. The terminal condition gives the same equality at $t=T$. The uniform convergence of $u^{\lambda}_k$ to $u$ on $\bar{Q}$ follows from the continuity of $u$ and the compactness of $\bar{Q}$.
\end{proof}

\section{Numerical Experiments}
\label{sec:numerical_experiment}

In these one-dimensional experiments, we compute $U^{\lambda}$ using the LF-type numerical Hamiltonian of Example \ref{example:lf_hamiltonian} with $\theta$ given by \eqref{eq:lf_viscosity}. Its monotonicity condition for a given slope bound $R$ is \eqref{ineq:monotone_cond}. In what follows, all numerical computations are carried out in Python on a laptop with an AMD Ryzen AI 9 365 processor (10 cores) and 32GB RAM.

\subsection{Example 1 (One-dimensional case)}
\label{subsec:experiment1}
\begin{figure}[ht]
\centering
{\includegraphics[height=4.5cm]{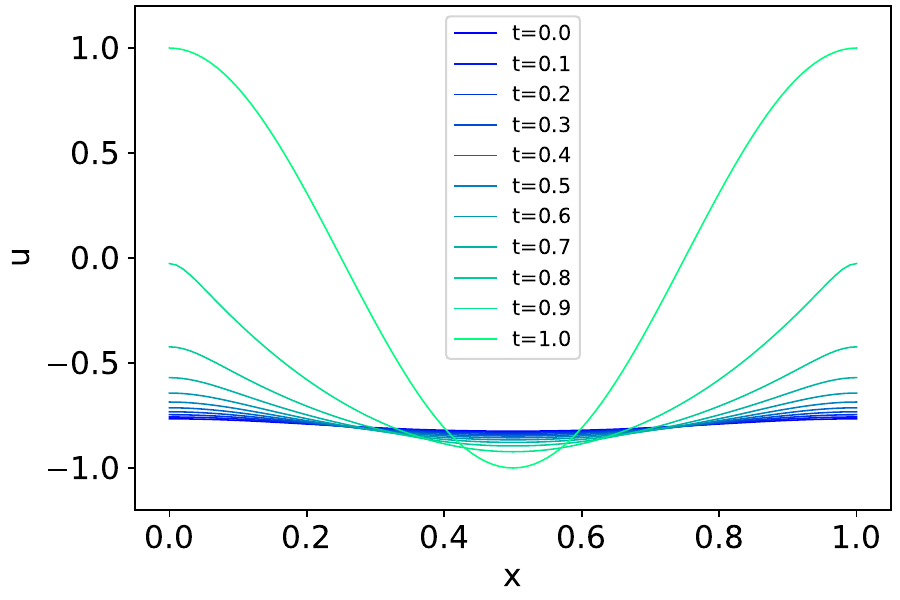}}
\vspace{-8pt}
\caption{Numerical approximation of the value function $u$}
\label{figure2}
\end{figure}

Let $\nu = 0.01$ and $T = 1.0$. We set the parameters as follows:
\begin{gather*}
u_T(x) := \cos(2\pi x), \qquad
H(t, x, p) := \frac{1}{2}|p|^2 - h(t, x)p - \frac{t}{2}\left|x-\frac{1}{2}\right|^2, 
\end{gather*}
where $h(t, x):=\frac{t}{4\pi}\sin(2\pi x)$. Figure \ref{figure2} shows a numerical approximation of $u$. We use this problem to compare the numerical schemes. The optimal control in the problem \eqref{eq:sop} is given by
$$
\bar{\alpha}(t, x) = -\del_p H(t, x, \del_x u(t, x)) = -\del_x u(t, x) + h(t, x).
$$
Hence, as can also be seen from the graph of $u$, the control $\bar{\alpha}$ acts so as to drive the state $(X_t)_{0 \le t \le T}$ toward $1/2$. This behavior is also consistent with the definitions of $u_T$ and $H$. Along the controlled trajectory, with $\bar{\alpha}_s=\bar{\alpha}(s, X_s)$, this feedback minimizes the cost
$$
\mathbb{E}\left[\int_t^T L(s, X_s, \bar{\alpha}_s)\, ds + u_T(X_T)\right], 
$$
where the Lagrangian is $L(t, x, v)=\frac{1}{2}|v-h(t, x)|^2+\frac{t}{2}\left|x-\frac{1}{2}\right|^2$.

We examine computational costs and convergence rates of the proposed scheme \eqref{prop_scheme}. For comparison, we consider the SL scheme: for $\phi \in \mathcal{B}(\mathcal{G}_{\Delta x})$, define
\begin{equation}
\label{eq:SL_update}
\mathcal{S}(\phi, n, i) := \inf_{\alpha \in \R} \left[\frac{1}{2} \sum_{s = \pm 1} \mathcal{I}[\phi]\left(\theta_{n, i}(s) + \alpha \Delta t\right) + L(t_n, x_i, \alpha) \Delta t \right], 
\end{equation}
where $\theta_{n, i}(s) := x_i + s \sqrt{2 \nu \Delta t}$. The SL approximation $U_{n, i}^{\mathrm{SL}}$ is then computed by
\begin{equation}
\begin{dcases}
U_{n-1, i}^{\mathrm{SL}} = \mathcal{S}\left(U_{n, \cdot}^{\mathrm{SL}}, n, i\right) & (n = N_t, N_t-1, \dots, 1, i \in \Lambda_x), \\
U_{N_t, i}^{\mathrm{SL}} = u_T(x_i) & (i \in \Lambda_x).
\end{dcases}
\end{equation}

For the quadratic Hamiltonian in this example, the Cole--Hopf substitution $\vhi=\exp(-u/(2\nu))$ gives the linear equation
\begin{equation*}
\label{CHHJB_eq}
\begin{dcases}
\del_t \vhi + \nu \del_x^2 \vhi + h\del_x\vhi
 = -\dfrac{H(t, x, 0)}{2\nu}\vhi & \text{in }Q, \\
\vhi(T, \cdot) = \exp\left(-\dfrac{u_T}{2\nu}\right) & \text{in }\T.
\end{dcases}
\end{equation*}
We discretize \eqref{CHHJB_eq} using an upwind finite difference scheme, which we call the \emph{CH scheme}. Related discretizations are given in \cite{I23, NS26_discrete}.

For the proposed scheme, we examine two cases $\lambda=\nu$ and $\lambda=1/2$ using the numbers of time steps listed in Table \ref{table1}. The slope parameter used in \eqref{ineq:monotone_cond} to select the time step is $R = 11.6559\dots$. In \eqref{eq:K0_def}, the spatial variation of the $p$-independent part of $H$ contributes to $C_{\mathcal{H}}^x$. For the SL scheme, we choose $N_t = N_x$ so that $\Delta t = \Delta x$. For the CH scheme, $N_t$ is chosen so that the CFL condition is satisfied:
\begin{equation}
\label{eq:CFL_cond}
\|h\|_{L^{\infty}(Q)} \frac{\Delta t}{\Delta x} + 2 \nu \frac{\Delta t}{(\Delta x)^2} \approx \frac{2}{3} < 1.
\end{equation}
For explicit treatment of the reaction term in \eqref{CHHJB_eq}, the left-hand side gains at most $6.25\, \Delta t$, since $\|H(\cdot, \cdot, 0)\|_{L^\infty(Q)}/(2\nu)=6.25$. The resulting bound remains below $1$ for the reported time steps.

Tables \ref{table1} and \ref{table2} list the number of time steps $N_t$ and the computation time, respectively, for the spatial grid sizes $N_x=300, 1200, 2100, 3000$. For the proposed scheme, $N_t$ grows linearly. Condition \eqref{ineq:monotone_cond1} allows a larger time step for $\lambda=\nu$ than for $\lambda=1/2$. Accordingly, the runs with $\lambda=\nu$ take about half as many time steps and are faster.

For the CH scheme, $N_t$ grows nearly quadratically. At $N_x=3000$, the proposed scheme with $\lambda=\nu$ uses about one eighth as many time steps and takes about one eighth as much time as the CH scheme. At the same grid size, it takes about twelve times as many steps as the SL scheme and uses about 3\% of its computation time.

\begin{table}[ht]
\caption{Values of $N_t$}
\centering
\label{table1}
\begin{tabular}{c|rrr} \hline
$N_x$ & Proposed ($\lambda = \nu$) & Proposed ($\lambda = 1/2$) & CH scheme\\ \hline \hline
$300$ & 3556 & 7041 & 2735 \\
$1200$ & 14224 & 28165 & 43343 \\
$2100$ & 24893 & 49289 & 132550 \\
$3000$ & 35562 & 70412 & 270358 \\ \hline
\end{tabular}
\end{table}

\begin{table}[ht]
\caption{Computation time [s]}
\centering
\label{table2}
\begin{tabular}{c|rrrr} \hline
$N_x$ & Proposed ($\lambda = \nu$) & Proposed ($\lambda = 1/2$) & CH scheme & SL scheme \\ \hline \hline
$300$ & 0.1604 & 0.2528 & 0.1023 & 0.2956 \\
$1200$ & 0.7568 & 1.4972 & 2.3878 & 6.9487 \\
$2100$ & 2.2937 & 3.9174 & 10.3480 & 56.3275 \\
$3000$ & 3.7574 & 6.7959 & 30.8144 & 128.7789 \\ \hline
\end{tabular}
\end{table}

\begin{figure}[ht]
\centering
{\includegraphics[height = 5cm]{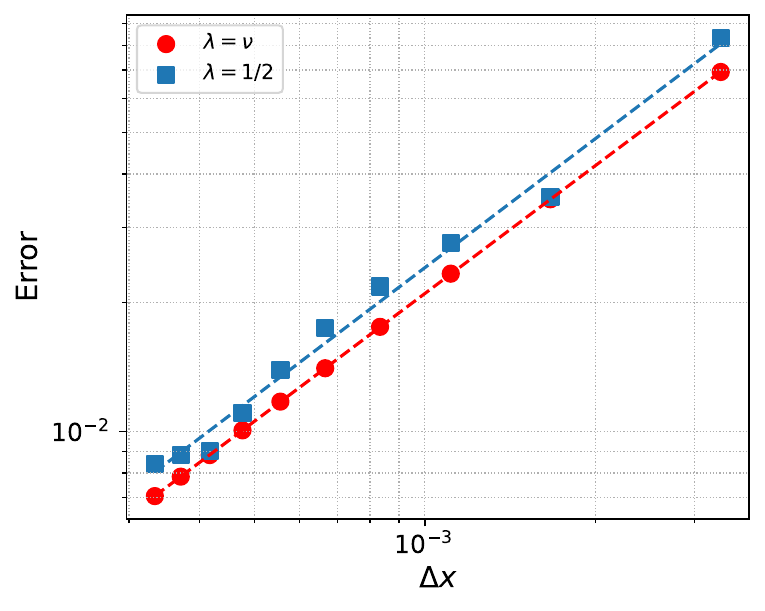}}
\caption{Maximum errors $\|U^{\lambda}-u_{\mathrm{ref}}\|_{\infty}$ and the corresponding regression lines for $\lambda=\nu$ (circles) and $\lambda=1/2$ (squares)}
\label{figure3}
\end{figure}

To examine the convergence rate, we compute a reference solution $u_{\mathrm{ref}}$ with the CH scheme on a sufficiently fine grid and measure the maximum error relative to this solution on the grid of $U^\lambda$. The observed rates with respect to $\Delta x$ in Figure \ref{figure3} are approximately
\begin{itemize}
\item $\|U^{\lambda}-u_{\mathrm{ref}}\|_{\infty} = \mathcal{O}\left((\Delta x)^{0.9917}\right)$ for $\lambda = \nu$, and
\item $\|U^{\lambda}-u_{\mathrm{ref}}\|_{\infty} = \mathcal{O}\left((\Delta x)^{1.0006}\right)$ for $\lambda = 1/2$.
\end{itemize}
(The convergence rates were estimated by linear regression on $\log(\Delta x)$ and $\log \|U^{\lambda}-u_{\mathrm{ref}}\|_{\infty}$ using \texttt{LinearRegression} from the \texttt{sklearn.linear\_model} library.) With the smooth terminal datum used here, we observe approximately first-order convergence in $\Delta x$ for both choices of $\lambda$. This behavior is consistent with the first-order error bound for sufficiently smooth solutions in Remark \ref{rem:main_thm2} (i). For $\lambda=\nu$, the time step is larger and the observed error is smaller than for $\lambda=1/2$.

\subsection{Example 2 (Modified scheme)}
\label{subsec:experiment2}
Next, we implement a modified scheme mentioned in Remark \ref{rem:improved_idea} and examine the computation time and the convergence rate. We summarize that modified scheme in Algorithm \ref{alg_mod_scheme}. Let $\widetilde{N}_t$ and $\widetilde{N}_x$ be the numbers of time steps and spatial intervals on the coarse grid, and let $\widetilde{R}_0$ be the maximum absolute spatial difference quotient of the coarse-grid solution. To allow for numerical errors, we use $R = \widetilde{R}_0+1$ on the fine grid. We also set $\lambda=\nu$ for the modified scheme. We set $\widetilde{N}_x = 100$ and choose $\widetilde{N}_t$ so that the monotonicity condition \eqref{ineq:monotone_cond1} is fulfilled. Here, $\widetilde{R}_0 = 6.2790\dots$. (This value is considered to be derived from the Lipschitz constant $2 \pi$ of the terminal condition $u_T$.)

\begin{algorithm}[ht]
\caption{Modified scheme}
\label{alg_mod_scheme}
\begin{algorithmic}[1]
\State Calculate $R_0$ by \eqref{eq:K0_def}. 
\State Choose a coarse $\widetilde{N}_x$ and select $\widetilde{N}_t$ using \eqref{ineq:monotone_cond} with $R=R_0$. Compute the numerical solution $\widetilde{U}^{\lambda}$ using \eqref{prop_scheme}.
\State Estimate the maximum slope on the coarse grid.
$$
\widetilde{R}_0 := \max_{\substack{0 \le n \le \widetilde{N}_t \\ 0 \le i < \widetilde{N}_x}} \left|\frac{\widetilde{U}^{\lambda}_{n, i+1} - \widetilde{U}^{\lambda}_{n, i}}{\Delta \widetilde{x}}\right|, \qquad \text{where $\Delta \widetilde{x} = \dfrac{1}{\widetilde{N}_x}$.}
$$
\State On the fine grid, choose $N_t$ using \eqref{ineq:monotone_cond} with $R=\widetilde{R}_0+1$ and compute $U^{\lambda}$ by \eqref{prop_scheme}.
\end{algorithmic}
\end{algorithm}

\begin{figure}[ht]
\centering
\begin{minipage}[t]{0.47\textwidth}
\centering
\captionof{table}{Number of time steps $N_t$ and computation time for the modified scheme (Algorithm \ref{alg_mod_scheme})}
\label{table3}
\begin{tabular}{c|rr} \hline
$N_x$ & Required $N_t$ & Computation time [s] \\ \hline \hline
$300$ & 2229 & 0.1444 \\
$600$ & 4459 & 0.2139 \\
$900$ & 6689 & 0.4406 \\
$1200$ & 8919 & 0.4945 \\
$1500$ & 11149 & 0.6641 \\
$1800$ & 13379 & 0.8567 \\
$2100$ & 15609 & 1.1587 \\
$2400$ & 17839 & 1.3983 \\
$2700$ & 20068 & 1.6881 \\
$3000$ & 22298 & 2.0051 \\ \hline
\end{tabular}
\end{minipage}
\hfill
\begin{minipage}[t]{0.47\textwidth}
\centering
\vspace{0pt}
{\includegraphics[height = 5cm]{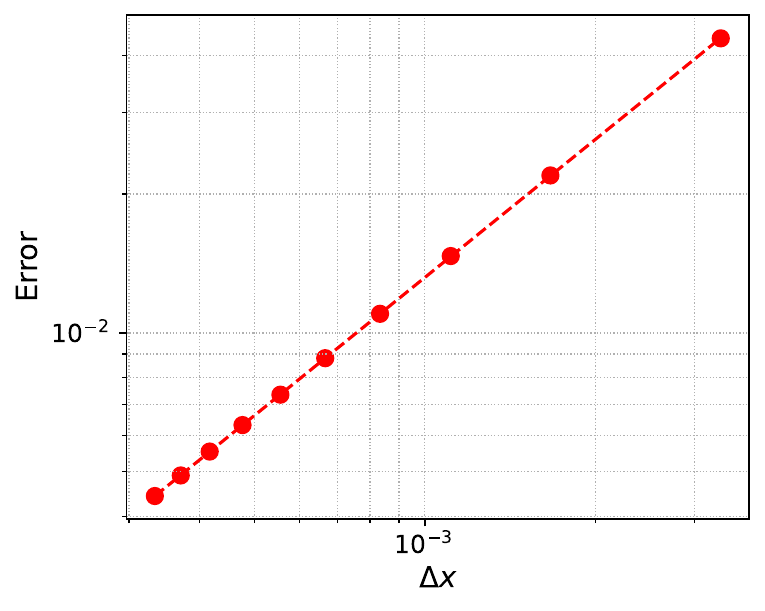}}
\caption{Maximum errors $\|U^{\lambda}-u_{\mathrm{ref}}\|_{\infty}$ (circles) and the regression line for the modified scheme with $\lambda=\nu$}
\label{figure4}
\end{minipage}
\end{figure}

Table \ref{table3} gives the number of time steps and the computation time for the modified scheme at each grid size. The reported times include the computation of $\widetilde{R}_0$ in steps 2 and 3 of Algorithm \ref{alg_mod_scheme}. The modified scheme takes about two thirds as many time steps as the original scheme with $\lambda=\nu$. As $N_x$ increases, the computation time approaches half that of the original scheme.

Figure \ref{figure4} shows that the observed convergence rate (w.r.t. $\Delta x$) is approximately $\|U^{\lambda} - u_{\mathrm{ref}}\|_{\infty} = \mathcal{O}\left((\Delta x)^{0.9931}\right)$. In particular, although we use the same value of $\lambda$ as in the previous example, replacing $R_0$ with $R$ allows us to take an even larger time step $\Delta t$. We also observe a further reduction in the error.

We note here that in order to verify the validity of the modified scheme (Algorithm \ref{alg_mod_scheme}), one must ensure that the difference quotient $(U^{\lambda}_{n, i+1} - U^{\lambda}_{n, i})/\Delta x$ indeed provides a good approximation of $\del_x u(t_n, x_i)$. For instance, in \cite[Theorem 3.2]{CS14} (see also \cite[Lemma 4.1]{ACC14}), after establishing convergence of the value functions as in Theorem \ref{main_thm3}, it is shown that the derivative of the mollification of the approximate solution $U^{\lambda}$ converges to $\del_x u$, whenever it exists. By adapting this argument, it may also be possible to discuss the convergence of the difference quotient. However, that argument requires the semiconcavity of the approximate solutions, and unlike the case treated in \cite{ACC14, CS14}, verifying this property for our proposed scheme is not necessarily straightforward.

\subsection{Example 3: The case where \texorpdfstring{$u_T$}{uT} is nonsmooth}

Finally, we numerically examine the convergence result established in Theorem \ref{main_thm3} by considering a terminal condition $u_T$ that does not satisfy the regularity assumption in Theorem \ref{main_thm2}. To this end, we consider the following problem. We set $\nu=0.2$, $T=1.0$, and
\begin{gather*}
u_T(x) := d_{\T}(x, 0), \qquad H(t, x, p):=|p|-e^{T-t}[1-\cos(2\pi x)], 
\end{gather*}
where $d_{\T}$ denotes the distance on $\T$. Hence, $u_T$ is not differentiable at $x=0$ or $x=1/2$ on $\T$.

In the following, we compute the numerical solution $U^{\lambda}$ with $\lambda = 1/2$. We note that $L_H^p(R)=1$ because the $p$-independent term does not affect the Lipschitz constant in $p$. Consequently, the monotonicity condition \eqref{ineq:monotone_cond} is the same for every $R$, including $R=R_0+1$ in Theorem \ref{main_thm3}, and hence $R_0$ need not be calculated in advance.

For comparison, we also examine the convergence of the schemes \eqref{scheme:ex1} and \eqref{scheme:ex2} introduced in Examples \ref{example:approx_derivative1} and \ref{example:approx_derivative2}, respectively. Both use the LF-type numerical Hamiltonian of Example \ref{example:lf_hamiltonian}. We refer to the first scheme \eqref{scheme:ex1} as the Lax--Friedrichs finite-difference scheme (LF-FD scheme) and to the second \eqref{scheme:ex2} as the Lax--Friedrichs stabilized semi-Lagrangian scheme (LF-SL scheme). We denote the numerical solutions of the LF-FD and LF-SL schemes by $\widetilde{U}^1$ and $\widetilde{U}^2$, respectively. We compare their errors and computational costs with those of the proposed scheme \eqref{prop_scheme}.

We recall that the monotonicity conditions for the LF-FD and LF-SL schemes are given, respectively, by
$$
\frac{2\nu\Delta t}{(\Delta x)^2}+\frac{\theta\Delta t}{\Delta x}\le 1\qquad \text{and} \qquad \sqrt{2\nu\Delta t}+\theta\Delta t\le\Delta x.
$$
In the numerical experiments below, we set $\theta=L_H^p(R)=1$. Both conditions impose the parabolic scaling $\Delta t=\mathcal{O}\left((\Delta x)^2\right)$.

We use $N_x=100, 200, \dots, 1000$. Table \ref{table4} lists the values of $N_t$ for three representative grid sizes. The reported values for the LF-FD and LF-SL schemes are nearly identical and grow quadratically in $N_x$. The reported values for the proposed scheme are smaller and grow linearly in $N_x$. Consequently, as shown in Table \ref{table5}, when $N_x=1000$, the computation times for the LF-FD and LF-SL schemes are approximately $160$ and $215$ times, respectively, that of the proposed scheme.

\begin{table}[ht]
\centering
\begin{minipage}[t]{0.48\textwidth}
\centering
\caption{Values of $N_t$ in Example 3}
\label{table4}
\begin{tabular}{c|rrr}
$N_x$ & Proposed & LF-FD & LF-SL\\
\hline\hline
$100$ & 200 & 4100 & 4198 \\
$500$ & 1000 & 100500 & 100998 \\
$1000$ & 2000 & 401000 & 401998 \\\hline
\end{tabular}
\end{minipage}
\hfill
\begin{minipage}[t]{0.48\textwidth}
\centering
\caption{Computation time [s]}
\label{table5}
\begin{tabular}{c|rrr}
$N_x$ & Proposed & LF-FD & LF-SL\\
\hline\hline
$100$ & 0.0061 & 0.4543 & 0.1617 \\
$500$ & 0.0307 & 2.7835 & 3.1893 \\
$1000$ & 0.0796 & 12.6784 & 17.1679 \\\hline
\end{tabular}
\end{minipage}
\end{table}

We next numerically examine the convergence guaranteed by Theorem \ref{main_thm3}. We compute a reference solution $u_{\mathrm{ref}}$ on a substantially finer mesh using the proposed scheme \eqref{prop_scheme} with the upwind numerical Hamiltonian
$$
\mathcal H(t, x, a, b)=\max\{a, 0\}-\min\{b, 0\}+H(t, x, 0).
$$
The first two terms are the upwind formula from Example \ref{example:upwind_hamiltonian} applied to $|p|$ with $p_0=0$, and the last term retains the $p$-independent part of $H$. We use a numerical configuration different from those used in the convergence tests, with the aim of reducing possible scheme-dependent effects in the error comparison.

\begin{figure}[ht]
\centering
{\includegraphics[height = 5cm]{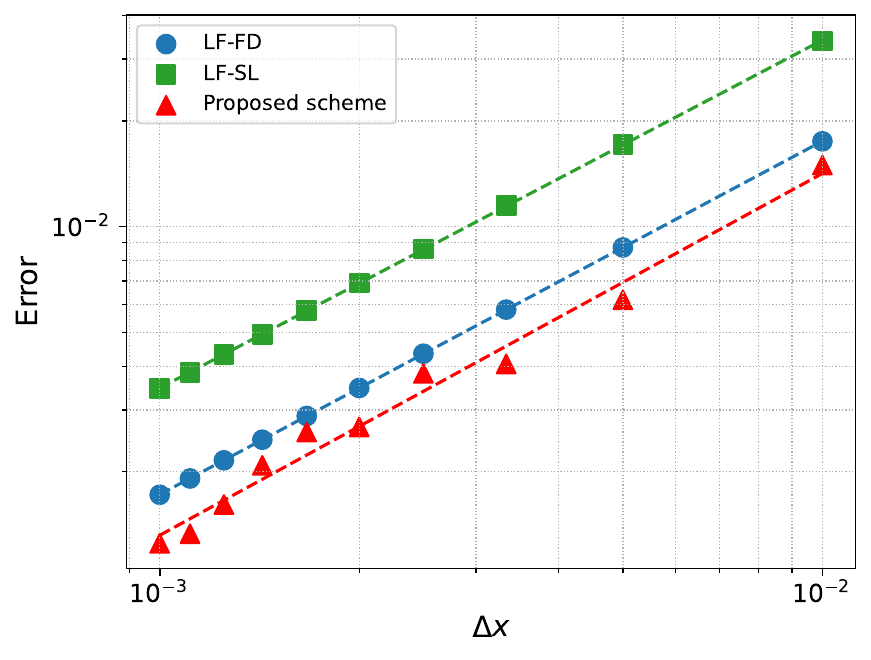}}
\caption{Maximum errors relative to $u_{\mathrm{ref}}$ and the corresponding regression lines for $U^{\lambda}$ (proposed scheme, triangles), $\widetilde{U}^1$ (LF-FD scheme, circles), and $\widetilde{U}^2$ (LF-SL scheme, squares)}
\label{figure5}
\end{figure}

As shown in Figure \ref{figure5}, the errors decrease as the spatial mesh is refined for all three schemes. More precisely, the observed convergence rates are approximately
\begin{itemize}
\item $\|\widetilde{U}^1-u_{\mathrm{ref}}\|_{\infty}=\mathcal{O}\left((\Delta x)^{1.0071}\right)$ for the LF-FD scheme, 
\item $\|\widetilde{U}^2-u_{\mathrm{ref}}\|_{\infty}=\mathcal{O}\left((\Delta x)^{0.9914}\right)$ for the LF-SL scheme, and
\item $\|U^{\lambda}-u_{\mathrm{ref}}\|_{\infty}=\mathcal{O}\left((\Delta x)^{1.0312}\right)$ for the proposed scheme \eqref{prop_scheme} with $\lambda=1/2$.
\end{itemize}
Thus, the observed order of convergence is approximately one for all three schemes. We emphasize, however, that this is an empirical observation specific to the present example and does not imply first-order convergence in general. In terms of convergence behavior alone, the proposed scheme does not differ substantially from the LF-FD and LF-SL schemes, although it yields slightly smaller errors in the present experiment. However, considering that the number of time steps used is reduced by a factor of approximately $200$ and that the computation time is also reduced by a factor of approximately $100$--$200$ for $N_x=1000$, the proposed scheme can be regarded as highly effective from the viewpoint of computational efficiency.

Finally, we note that the convergence of the LF-FD scheme can be established by essentially the same arguments as those used for the proposed scheme \eqref{prop_scheme}. In particular, analogues of Theorems \ref{main_thm1} and \ref{main_thm2} can be proved in the same manner. Moreover, since the term $(\Delta x_k)^2/\Delta t_k$ does not appear in the analogue of the local error bound \eqref{ineq:consistency}, the analogue of Theorem \ref{main_thm3} does not require the condition $(\Delta x_k)^2/\Delta t_k\to0$, which is incompatible with its monotonicity condition.

For the LF-SL scheme, the interpolation term $(\Delta x)^2/\Delta t$ in the local error bound does not tend to zero under the CFL condition \eqref{eq:CFL_example2}, as explained in Example \ref{example:approx_derivative2}. Thus the estimate used to prove Theorem \ref{main_thm3} does not by itself establish convergence on these meshes. For the meshes in Table \ref{table4}, $\sqrt{2\nu\Delta t}\le\Delta x$, so the two displaced points lie in the cells adjacent to $x_i$. Linear interpolation then gives the diffusion coefficient $\Delta x\sqrt{2\nu\Delta t}/(2\Delta t)$ for the centered second difference arising from the SL average in \eqref{scheme:ex2}. Its values at $N_x=100,500,1000$ are approximately $0.2049$, $0.2010$ and $0.2005$, respectively, compared with $\nu=0.2$.

\section{Conclusion and Future Work}
\label{sec:conclusion}
We proposed an explicit scheme for viscous HJ equations that combines a numerical Hamiltonian with an SL-type approximation of diffusion. With the LF-type numerical Hamiltonian of Example \ref{example:lf_hamiltonian}, a closed-form expression for $H$ eliminates the need to minimize over controls. The same scheme applies when $H$ is computed from $L$ via \eqref{eq:Lagrangian_and_Hamiltonian}.

Reserving part of the weight at the central grid point for the Hamiltonian term makes the LF-type scheme monotone on $X_R$ for $\Delta t=c\Delta x$ with sufficiently small $c>0$ independent of $\nu$ (Example \ref{example:num_Hamilonian1}). Under this scaling, Theorem \ref{main_thm2}(2) gives a maximum-norm error of $\mathcal{O}(\Delta x)$ for $\eta=2$. For Lipschitz terminal data, Theorem \ref{main_thm3} establishes uniform convergence to the viscosity solution under the stated comparison, monotonicity, and consistency assumptions.

We conclude with three directions for future work.

\begin{itemize}
\item (\emph{Extension to degenerate HJB equations}) A natural extension is to allow the diffusion coefficient $\nu$ to depend on $(t, x)$ and to vanish. In one space dimension, we expect the arguments for Theorems \ref{main_thm1}, \ref{main_thm2}, and \ref{main_thm3} to extend to this setting. In higher dimensions, the main difficulty is to establish the mesh-independent Lipschitz estimate in Theorem \ref{main_thm1} (i). Given such an estimate, the remaining arguments carry over with minor modifications.
\item (\emph{Error estimates for viscosity solutions}) Theorem \ref{main_thm3} gives no rate of convergence. We seek an error estimate for Lipschitz terminal data when $\Delta t=c\Delta x$. One possible approach is to adapt Krylov's method of shaking the coefficients \cite{Kry00}, taking into account the limitations on convergence rates for Bellman equations with constant coefficients \cite{Kry97}. For a fully discrete SL scheme, Debrabant and Jakobsen \cite[Corollary 7.3]{DJ13} obtained an error bound of order $(\Delta x)^{1/5}$ under the mesh scaling specified there.
\item (\emph{Application to MFGs}) We plan to use the proposed scheme for the HJB equation in iterative methods for MFGs. The $\theta$-scheme in \cite{BLP23, LP25} imposes a parabolic time-step restriction and an upper bound on $\Delta x$ proportional to $\nu$ for fixed $\theta$ and a fixed bound on the controls. A key question is whether a coupled discretization of the HJB and Fokker--Planck equations can retain the time step $\Delta t=c\Delta x$ with $c$ independent of $\nu$.
\end{itemize}

\section*{Acknowledgments}
This work was supported by JST SPRING, Grant Number JPMJSP2108. The author thanks Professor Norikazu Saito (The University of Tokyo) for his valuable advice and insightful discussions during the course of this research.

\section*{Data availability statement}
The data supporting the findings of this study are available
from the corresponding author upon reasonable request.

\bibliographystyle{plain}
\bibliography{Bibliography}

\end{document}